\documentclass{amsart}
\usepackage{mathrsfs}
\usepackage{amsfonts}
\usepackage{amssymb}
\usepackage{bbm}
\usepackage{graphicx}
\usepackage{enumerate}
\usepackage{color}
\usepackage{tikz}
\usetikzlibrary{arrows,shapes,chains}
\usepackage{shuffle}

\numberwithin{equation}{section}

\allowdisplaybreaks
\theoremstyle{definition}
\newtheorem{theorem}{Theorem}[section]
\newtheorem{definition}[theorem]{Definition}

\newtheorem{lemma}[theorem]{Lemma}
\newtheorem{corollary}[theorem]{Corollary}
\newtheorem{question}[theorem]{Question}
\newtheorem{proposition}[theorem]{Proposition}
\newtheorem{example}[theorem]{Example}
\newtheorem{construction}[theorem]{Construction}
\newtheorem{remark}[theorem]{Remark}

\newcommand{\Supp}{\operatorname{Supp} }

\newcommand{\Com}{{\mathcal{C}om}}

\newcommand{\GK}{\operatorname{GKdim}}

\newcommand{\id}{\operatorname{id}}
\newcommand{\Id}{\operatorname{Id}}

\newcommand{\NN}{\mathbb{N}}

\newcommand{\FF}{\mathbb{F}}
\newcommand{\fm}{\mathfrak{m}}

\newcommand{\GG}{\mathcal{G}}
\newcommand{\II}{\mathcal{I}}
\newcommand{\JJ}{\mathcal{J}}
\newcommand{\PP}{\mathcal{P}}
\newcommand{\QQ}{\mathcal{Q}}
\newcommand{\SO}{\mathcal{S}}
\newcommand{\SG}{\mathbb{S}}
\newcommand{\AG}{\mathbb{A}}
\newcommand{\triv}{\mathbf{tr}}
\newcommand{\extn}{\mathbf{ex}}
\newcommand{\sign}{\mathbf{sg}}
\newcommand{\VV}{\mathcal{V}}

\newcommand{\WW}{\mathcal{W}}
\newcommand{\XX}{\mathcal{X}}
\newcommand{\x}{\textsf{x}}

\newcommand{\TM}{\operatorname{TM}(\mathcal{X})}
\newcommand{\Tr}{\operatorname{Tr}}
\newcommand{\TX}{\mathcal{T}(\mathcal X)}
\newcommand{\Ext}{\operatorname{Ext}}

\newcommand{\gsb}{Gr\"obner-Shirshov basis}
\newcommand{\gsbs}{Gr\"obner-Shirshov bases}
\newcommand{\lm}{\overline}
\newcommand{\lt}{\operatorname{lt}}
\newcommand{\lc}{\operatorname{lc}}

\newcommand{\Irr}{\operatorname{Irr}}

\newcommand{\wt}{\operatorname{wt}}
\newcommand{\h}{\operatorname{h}}
\newcommand{\bran}{\operatorname{bran}}
\newcommand{\Int}{\operatorname{Int}}
\newcommand{\Leaves}{\operatorname{Leaves}}
\newcommand{\Root}{\operatorname{Root}}
\newcommand{\Parent}{\operatorname{Parent}}
\newcommand{\Child}{\operatorname{Child}}
\newcommand{\Ar}{\operatorname{Ar}}
\newcommand{\TIV}{\operatorname{TIV}}

\newcommand{\Path}{\operatorname{Path}}
\newcommand{\Piv}{\operatorname{Pivot}}
\renewcommand{\Vert}{\operatorname{Vert}}
\newcommand{\n}{\textsf{n}}
\newcommand{\STM}{\operatorname{STM}(\mathcal{X})}

\newcommand{\TXsh}{\mathcal{T}_\shuffle(\mathcal{X})}

\newcounter{ITEM}
\newcommand\ITEM[1]{\setcounter{ITEM}{#1}\leavevmode\hbox{\rm(\roman{ITEM})}}

\usepackage{hyperref}
\title{Just-infinite operads and Bergman's gap theorem for symmetric operads}

\author[Li]{Yu Li}
\address{School of Mathematics and Statistics,
Huizhou University, Huizhou, Guangdong 516007, China}
\email{liyu820615@126.com}

\author[Qi]{Zihao Qi}
\address{Department of Mathematics,
Fudan University, Shanghai 200433, China}
\email{qizihao@foxmail.com}

\author[Xu]{Yongjun Xu}
\address{School of Mathematical Sciences, Qufu Normal University,
Qufu 273165, China}
\email{yjxu2002@163.com}

\author[Zhang]{James J. Zhang}
\address{Department of Mathematics, Box 354350,
University of Washington, Seattle, Washington 98195, USA}
\email{zhang@math.washington.edu}

\author[Zhang]{Zerui Zhang$^{*}$}
\address{School of Mathematical Sciences,
South China Normal University,
Guangzhou 510631, China;Key Laboratory of Mathematical Foundation and Computation in Nonlinear Sciences of Guangdong Higher Education Institutes, South China Normal University}
\email{zeruizhang@scnu.edu.cn}

\author[Zhao]{Xiangui Zhao}
\address{School of Mathematics and Statistics,
Huizhou University, Huizhou, Guangdong 516007, China}
\email{zhaoxg@hzu.edu.cn}

\thanks{$^*$ Corresponding author}



\begin{document}

\begin{abstract}
In this paper, we investigate the realizability of the GK-dimension for different classes of operads.
Let $R_{\GK}=\{0\}\cup\{1\}\cup[2,\infty) \cup \{\infty\}$. First, we prove that for every nonzero real number $r\in R_{\GK}$,   there exists a just-infinite prime finitely generated nonsymmetric operad with GK-dimension $r$.
For symmetric operads, we prove Bergman's gap theorem, which states that the GK-dimension of a finitely generated symmetric operad cannot lie strictly between
1 and 2. This result answers an open question posed in 2020. Furthermore, we show that for every nonzero real number $r\in R_{\GK}\setminus (2,3)$, there exists a just-infinite prime  finitely generated symmetric operad with GK-dimension $r$.
For shuffle operads, we show that for every nonzero real number $r\in R_{\GK}$, there exists a just-infinite prime  finitely generated shuffle operad with GK-dimension $r$.
Notably, by relaxing the just-infinite condition, we show that for every real number
$r\in (1,2)$, there exists a two-generated shuffle operad with GK-dimension $r$.

\end{abstract}

\maketitle

\tableofcontents

\setcounter{section}{-1}

\section{Introduction}
\label{xxsec0}

Let $\FF$ be a base field. Unless explicitly stated otherwise, the term ``algebra" means a unital associative algebra over $\FF$. For an algebra $A$, its Gelfand-Kirillov dimension (abbreviated as GK-dimension) is defined by
\[
\GK(A):=\sup_V\; \{ \limsup_{n\to\infty} \;
\log_n [\dim_{\FF}(\sum_{i=0}^{n}V^i)]\},
\]
where the supremum is taken over all finite-dimensional subspaces $V\subseteq A$. A similar definition applies to nonassociative algebras. GK-dimension has become a standard and powerful invariant in the study of both associative and nonassociative algebras. For further background and a systematic account of its properties for algebras and modules, we refer the reader to \cite{KL00}.

The possible values of the GK-dimension of an algebra constitute the set
\begin{equation}
\label{E0.0.1}\tag{E0.0.1}
R_{\GK}:=\{0\}\cup\{1\}\cup[2,\infty) \cup \{\infty\}.
\end{equation}
The impossibility of values in $(0,1)$ follows immediately from the definition. Whether an algebra $A$ with $1<\GK(A)<2$ could exist remained an open question for several years, until Bergman \cite[Theorem 2.5]{KL00} proved that no such algebra exists. Bergman's gap theorem also admits analogues in certain other classes of algebras, such as Jordan algebras \cite{MZ96}, dialgebras \cite{zhang2019no}  and
nonsymmetric operads \cite{QXZZ23}. In contrast, Lie algebras \cite{Pet97}, brace algebras \cite{LMZZ25} and Jordan superalgebras \cite{PS19} with GK-dimension strictly between $1$ and $2$ do exist.

The concept of an operad originated in the late 1960s and early 1970s through the work of Boardman--Vogt \cite{BV73} and May \cite{Ma72}, in connection with the study of iterated loop spaces. From the 1990s onward, operad theory has developed into an important tool in homological algebra, category theory, algebraic geometry, and mathematical physics. This development was stimulated by several influential works: the Koszul duality theory of operads due to Ginzburg--Kapranov \cite{GK94}, the operadic approaches to the formality theorem by Kontsevich \cite{Ko99,Ko03} and Tamarkin \cite{Ta98}, and Getzler's study of topological field theories \cite{Get94, Get95}.

This paper is concerned with the realizability of the GK-dimension across different classes of operads. For locally finite operads, the GK-dimension was introduced in \cite[p.~400]{KP15} and \cite[Definition 4.1]{BYZ20}. Recall that an operad $\PP$ is \emph{locally finite} if each component $\PP(i)$ is finite dimensional over the base field $\FF$. For such an operad, the \emph{GK-dimension} of $\PP$ is defined by
\[
\GK(\PP):=\limsup_{n\to\infty} \;
\log_n\left(\sum_{i=0}^n\dim_{\FF} \PP(i)\right).
\]

In \cite[Theorem 1.1]{QXZZ23},  the authors proved a version of
Bergman's gap theorem for nonsymmetric operads: {\it there is no
finitely generated nonsymmetric operad with Gelfand-Kirillov
dimension strictly between 1 and 2}. \cite[Question 1.8]{QXZZ23}
asks if Bergman's gap theorem holds for symmetric operads.
One of the main results of this paper answers this question
affirmatively:

\begin{theorem} [Bergman's gap theorem for symmetric operads]
\label{xxthm0.3}
The Gelfand-Kirillov dimension of a finitely generated symmetric
operad cannot be strictly between 1 and 2.
\end{theorem}

In contrast, we show that
Bergman's gap theorem fails for shuffle operads.
More precisely, we have the following theorem.

\begin{theorem}
\label{xxthm0.5}
For every real number $r\geq 1$, there exists a two-generated
shuffle operad with GK-dimension $r$.
\end{theorem}

For associative algebras, Vishne~\cite{Vi} proved a very strong result: {\it
for every real number $r \geq 2$, there is a primitive just-infinite
affine monomial algebra with Gelfand-Kirillov dimension $r$.}
Motivated by this, we investigate analogous realizations with both primeness and just-infiniteness for nonsymmetric, symmetric, and shuffle operads, respectively.

As shown in \cite{QXZZ23}, every value $r\in R_{\GK}$ is already realized by finitely generated locally finite nonsymmetric operads, and every value $r\in R_{\GK}\setminus (2,3)$ by finitely generated locally finite symmetric operads; moreover, Constructions \ref{xxcon2.2} and \ref{xxcon3.2} are taken from \cite{QXZZ23}. The new ingredients here are primeness and just-infiniteness, which we establish in the nonsymmetric, symmetric, and shuffle settings. More precisely, we obtain the following results:
\begin{theorem}
\label{xxthm0.2}
For every nonzero real number $r\in R_{\GK}$, there exists a just-infinite prime
finitely generated nonsymmetric operad with
GK-dimension $r$.
\end{theorem}

\begin{theorem}
\label{xxthm0.4}
For every nonzero real  number $r\in R_{\GK}\setminus (2,3)$, there exists a just-infinite
prime finitely generated symmetric operad with GK-dimension $r$.
\end{theorem}

\begin{theorem}
\label{xxthm0.6}
For every nonzero real  number $r\in R_{\GK}$, there exists a just-infinite
prime finitely generated shuffle operad with GK-dimension $r$.
\end{theorem}

Theorems \ref{xxthm0.2} and \ref{xxthm0.6}
realize every nonzero real value in $R_{\GK}$ by just-infinite prime
examples, while Theorem \ref{xxthm0.4} leaves the interval $(2, 3)$ open. The following questions concerning the intervals $(2,3)$ for symmetric operads and $(1,2)$ for prime (resp.\ just-infinite) shuffle operads remain open and merit further investigation.

\begin{question}
\label{que:sym}
Is there a prime (resp.\ just-infinite) finitely generated symmetric operad with GK-dimension strictly between $2$ and $3$?
\end{question}

\begin{question}
\label{que:shuffle}
Is there a prime (resp.\ just-infinite) finitely generated shuffle operad with GK-dimension strictly between $1$ and $2$?
\end{question}

This paper is organized as follows. In Section~\ref{xxsec1}, we recall Vishne's result on the GK-dimension of primitive just-infinite algebras.
In Section~\ref{xxsec2}, we recall the basic definitions of nonsymmetric operads and  Gr\"obner-Shirshov bases for nonsymmetric operads. We then present a construction of a nonsymmetric operad from an $\NN$-graded algebra and use this construction to prove Theorem~\ref{xxthm0.2}.
In Section~\ref{xxsec3}, we recall the basic definitions of symmetric operads and prove Theorem~\ref{xxthm0.3}. We recall a construction of a symmetric operad from an $\NN$-graded algebra, and use it to prove Theorem~\ref{xxthm0.4}.
In Section~\ref{xxsec4}, we first recall the basic definitions of shuffle operads, then present a construction of a shuffle operad from an $\NN$-graded algebra, and use it to prove Theorem~\ref{xxthm0.6}. We also recall free shuffle operads and prove Theorem~\ref{xxthm0.5}.

We have posted an earlier manuscript \cite{LQ26} on arXiv, which contains the material of the present paper as well as additional results. It has since been reorganized into two papers: the present one, and a second paper containing the remaining material and related results. The arXiv manuscript \cite{LQ26} will not be submitted for journal publication and is kept for the record only.

\section{Vishne's result}
\label{xxsec1}
In this section, we recall Vishne's result on the growth of primitive just-infinite algebras.

Let $\NN$ be the set of natural numbers. An $\NN$-graded locally finite algebra $A$ is called {\it just-infinite} (or {\it projectively simple}) if $\dim(A)=\infty$ and $\dim A/I <\infty$ for every nonzero graded ideal $I$ of $A$ \cite[Definition 1.1]{RRZ06}.  

Note that every  graded just-infinite algebra is graded prime; see \cite[Lemma 1.3(b)]{RRZ06}.  
Throughout this article, when we say that an $\NN$-graded  algebra 
$A$  is prime, we always mean that 
$A$  is graded prime.

\begin{theorem}\cite{Vi}
\label{xxthm0.1}
For every real number $r \geq 2$, there is a primitive just-infinite
affine monomial algebra with Gelfand-Kirillov dimension $r$.
\end{theorem}
\begin{remark}\label{r1.2}
Since the polynomial algebra $\FF[x]$ is just-infinite of GK-dimension 1,   Theorem \ref{xxthm0.1} shows that  for every nonzero real number $r\in R_{\GK}$, there exists a finitely generated connected graded just-infinite algebra of GK-dimension $r$.

\end{remark}

\section{Nonsymmetric operads}
\label{xxsec2}
In this section, we recall the definition of nonsymmetric operads and the theory of \gsbs\ for them. We then introduce a construction of such operads from $\NN$-graded algebras and use this construction to prove Theorem \ref{xxthm0.2}.
\subsection{Definition}
\label{xxsec2.1}
We recall the  definition \cite[Definition 3.2.2.3]{BD16}
of a nonsymmetric operad via partial compositions (see also \cite[Chapter 5]{LV12}).

\begin{definition}
\label{xxdef1.1}
A \emph{nonsymmetric operad} or simply \emph{ns operad} is
a collection of $\FF$-spaces $\PP=\{\PP(n)\}_{n\geq0}$
equipped with an element $\id\in\PP(1)$ (called the
\emph{identity element}) and maps (called \emph{partial
compositions}), for $1\leq i\leq n$,
\[
\circ_i:\PP(n)\otimes \PP(m)\to \PP(n+m-1),\quad
\alpha\otimes \beta\mapsto\alpha\circ_i\beta,
\]
which satisfy the following properties for all $\alpha\in\PP(n)$,
$\beta\in\PP(m)$ and $\gamma\in \PP(r)$:
\begin{enumerate}[(i)]
\item
(sequential axiom)
\begin{align}
\label{E2.1.1}\tag{E2.1.1}
(\alpha\circ_i\beta)\circ_j\gamma=
\alpha\circ_i(\beta\circ_{j-i+1}\gamma)\ \text{ for } i\leq j\leq i+m-1;
\end{align}
\item
(parallel axiom)
\begin{align}
\label{E2.1.2}\tag{E2.1.2}
(\alpha\circ_i\beta)\circ_j\gamma=
\begin{cases}
(\alpha\circ_{j-m+1}\gamma)\circ_i\beta,& i+m\leq j\leq n+m-1,\\
(\alpha\circ_{j}\gamma)\circ_{i+r-1}\beta,& 1\leq j\leq i-1;
\end{cases}
\end{align}
\item
(unit axiom)
\begin{align}
\label{E2.1.3}\tag{E2.1.3}
\id\circ_1\alpha=\alpha,\quad
\alpha\circ_i\id=\alpha\ \text{ for }1\leq i\leq n.
\end{align}
\end{enumerate}
\end{definition}
The {\it arity} of an element $\nu\in \PP(n)$ is defined to be
$\Ar(\nu)=n$, and
for all~$\mu\in \PP(n)$ and $\mu_1,\dots, \mu_n\in \PP$, we define
$$\mu\circ(\mu_1,\dots, \mu_n)=(\dots((\mu\circ_n\mu_n)\circ_{n-1}\mu_{n-1})\circ_{n-2}\cdots \circ_1\mu_1).$$

A collection $\PP=\{\PP(n)\}_{n\geq0}$ of spaces (in particular,
an operad) is called \emph{finite dimensional} if the
\emph{dimension of $\PP$} is finite, i.e.,
$\dim\PP:=\dim\left(\oplus_{n\geq0}\PP(n)\right)<\infty$;
$\PP$ is called \emph{locally finite}
(respectively, \emph{reduced}, \emph{connected}) if
$\PP(n)$ is finite dimensional for all $n\in\NN$
(respectively, if $\PP(0)=0$, if $\PP(1)=\FF\id\cong \FF$).
Throughout, every (nonsymmetric, symmetric or shuffle) operad
is assumed to be locally finite, reduced and connected.

We say a collection $\VV=\{\VV(n)\}_{n\geq0}$ of spaces
is a \emph{subcollection} of $\PP$ if $\VV(n)$ is a
subspace of $\PP(n)$ for all $n\geq0$. Furthermore, if
a subcollection $\VV$ contains the identity id and is closed under the partial
compositions of $\PP$, then we call $\VV$ a \emph{suboperad}
of $\PP$.

An \emph{ideal} $\II$ of a nonsymmetric operad $\PP$ is a
subcollection of $\PP$ such that every composition
$f\circ_i g$ lies in $\II$ whenever at least one of $f$
and $g$ lies in $\II$. Given a subcollection
$\mathcal{S}$ of $\PP$, the \emph{ideal of $\PP$ generated
by $\mathcal{S}$}, denoted by $\Id(\mathcal{S})$, is the
smallest ideal of $\PP$ (with respect to inclusion) that
contains $\mathcal{S}$.

Let $\II$ and $\JJ$ be two subcollections of a nonsymmetric operad $\PP$. We define
$\II\circ \JJ$ as the subcollection  of~$\PP$ spanned by
$x\circ_i y$ for all $x\in \II$, $y\in \JJ$ and $1\leq i\leq \Ar(x)$.
For the cases where $\PP$ is a symmetric or a shuffle operad,  the corresponding definitions of
$\II\circ \JJ$ are
given in Section \ref{xxsec3.1} and Section
\ref{xxsec4.1}, respectively.

We define a prime or just-infinite nonsymmetric (symmetric, shuffle) operad as follows.

\begin{definition}
\label{zzdef1.5}
Let $\PP$ be a nonsymmetric (symmetric, shuffle) operad.
\begin{enumerate}
\item[(1)]
We say $\PP$ is {\it prime} if for all nonzero ideals $\II$
and $\JJ$ of $\PP$, $\II\circ \JJ\neq 0$.
\item[(2)]
We say $\PP$ is {\it just-infinite} if $\dim(\PP)=\infty$ and $\dim \PP/\mathcal{I} <\infty$ for every nonzero ideal $\mathcal{I}$ of $\PP$.
\end{enumerate}
\end{definition}

\subsection{\gsbs\ of nonsymmetric operads}
\label{xxsec1.2}
In this subsection, we recall, for later use, some background material on trees and \gsbs\ of nonsymmetric operads; see \cite[Chapter 3]{BD16} for more details.

\begin{definition}
\label{xxdef1.4}
A \emph{rooted tree} $\tau$ consists of
\begin{itemize}
\item
a finite set $\Vert(\tau)$ of \emph{vertices},
which is a disjoint union
\[
\Vert(\tau)=\Int(\tau)\sqcup \Leaves(\tau)\sqcup \{\Upsilon\},
\]
where elements of the possibly empty set $\Int(\tau)$
are called \emph{internal vertices} of $\tau$, elements
of the nonempty set $\Leaves(\tau)$ are called \emph{leaves}
of $\tau$, and the element $\Upsilon$ is called the \emph{root}
of $\tau$ and denoted by $\Root(\tau)$; and
\item
a \emph{parent function}
\[
\Parent=\Parent_{\tau}:\Vert(\tau)\setminus\{\Upsilon\}\to
\Vert(\tau)\setminus \Leaves(\tau)
\]
such that
$|\Parent^{-1}(\Upsilon)|=1$, $|\Parent^{-1}(v)|\geq 1$ for
all $v\in\Int(\tau)$, and the \emph{connectivity condition}
is satisfied: for each vertex $v\neq \Upsilon$, there exist
$h\in\NN^*$ and vertices
$v_0=\Upsilon, v_1,\dots, v_{h-1}, v_h=v$,
such that $v_i=\Parent(v_{i+1})$ for $0\leq i\leq h-1$.
\end{itemize}
\end{definition}

For a rooted tree $\tau$ and a vertex
$v\in\Vert(\tau)\setminus\{\Root(\tau)\}$, let $h$ and
$v_0,\dots,v_h$ be as in Definition \ref{xxdef1.4}. Both
$h$ and the sequence $v_0,v_1,\dots,v_h$ are uniquely
determined by $v$; they are called the \emph{height} of
$v$ (written $\h(v)$) and the \emph{path from the root to
$v$}, respectively.

The \emph{height} of $\tau$ is defined by
\[
\h(\tau):=\max\{\h(v):v\in\Int(\tau)\}.
\]
For $v\in \Vert(\tau)\setminus\Leaves(\tau)$, the elements
of $\Child(v):=\Parent^{-1}(v)$ are called the
\emph{children} of $v$. More generally, the
\emph{descendants} of $v$ are
\[
\Child^{\infty}(v):=\{v'\in\Vert(\tau):\Parent^i(v')=v
\text{ for some }i\in\NN^*\}.
\]
The number of children of $v$ (respectively, the number
of leaves of $\tau$) is called the \emph{arity} of $v$
(respectively, of $\tau$), denoted by $\Ar(v)$
(respectively, $\Ar(\tau)$). The \emph{weight} of $\tau$
is defined by $\wt(\tau):=|\Int(\tau)|$. The unique tree
of weight $0$ is called the \emph{trivial (rooted) tree},
denoted by $\tau_0$; its only two vertices are the root
$\Root(\tau_0)$ and the leaf in
$\Child(\Root(\tau_0))$. For a nontrivial rooted tree,
the unique child of the root must be an internal vertex.

For rooted trees $\tau$ and $\tau'$, a map
$\varphi:\Vert(\tau)\to \Vert(\tau')$ will be abbreviated
as $\varphi:\tau\to \tau'$. An \emph{isomorphism} from
$\tau$ to $\tau'$ is a bijection $\varphi:\tau\to \tau'$
compatible with the parent functions, i.e.,
\[
\varphi(\Parent_{\tau}(v))=\Parent_{\tau'}(\varphi(v)),
\quad \forall v\in\Vert(\tau)\setminus\{\Root(\tau)\}.
\]
We say that $\tau$ is \emph{isomorphic} to $\tau'$ if an
isomorphism from $\tau$ to $\tau'$ exists.

\begin{definition}
\label{xxdef1.7}
A \emph{planar rooted tree} (\emph{PRT}, for short) is a
rooted tree together with a planar structure, i.e., a total
order on $\Child(v)$ for each
$v\in\Vert(\tau)\setminus\Leaves(\tau)$.
\end{definition}

The planar structure of a PRT $\tau$ induces a total order
on $\Vert(\tau)$ as follows. Given distinct vertices $u$
and $u'$, consider the paths from the root to $u$ and to
$u'$:
\[
v_0=\Upsilon,v_1,\dots,v_{\h(u)};\
v'_0=\Upsilon,v'_1,\dots,v'_{\h(u')}.
\]
We declare $u<u'$ if either
\begin{enumerate}[(i)]
\item
$\h(u)<\h(u')$ and $v_0=v'_0,v_1=v'_1,
\dots,v_{\h(u)}=v'_{\h(u)}$, or
\item
there is $1\leq k\leq \min\{\h(u),\h(u')\} -1$ such that
$v_0=v'_0,v_1=v'_1,\dots,v_k=v'_k$ and
$v_{k+1}< v'_{k+1}$.
\end{enumerate}
When no confusion can arise, we identify the leaves with
the positive integers $1,2,\dots,\Ar(\tau)$, so that
$\Leaves(\tau)=\{1,2,\dots,\Ar(\tau)\}$ and the order on
$\Leaves(\tau)$ is the obvious one. A PRT is drawn on the
plane so that the planar order on $\Child(v)$ is given by
the left-to-right order of the corresponding vertices. A
PRT $\tau$ is \emph{isomorphic} to a PRT $\tau'$ if there
is a rooted tree isomorphism $\varphi:\tau\to \tau'$ such
that $\varphi(u)<\varphi(v)$ whenever $u<v$, for all
$u,v\in \Vert(\tau)$.

Let $\tau$ be a PRT. An internal vertex $v$ is called a
\emph{top internal vertex} if its children are all leaves.

A \emph{branch} of $\tau$ is a path from the root to a top
internal vertex $v$, denoted by $\bran(v)$. A PRT is called a
\emph{single-branched tree} if it has exactly one branch.
The planar structure of $\tau$ induces an order on branches
of $\tau$:
\begin{center}
$\bran(v)>\bran(v')$ if $\h(v)>\h(v')$, or  $\h(v)=\h(v')$
and $v>v'$.
\end{center}
The maximal branch of $\tau$ is called the \emph{pivot branch}
of $\tau$. Denote by $\Piv(\tau)$ the set of all {vertices} of
$\tau$ that belong to the pivot branch of $\tau$. The top
internal vertex of $\tau$ belonging to $\Piv(\tau)$ is called
the \emph{pivot top internal vertex}, denoted by $\TIV(\tau)$.

\begin{lemma}
\label{xxlem1.9}
Let $\tau$ be a PRT. Suppose that $\emptyset\neq V'
\subseteq \Int(\tau)$ satisfies the following conditions:
\begin{enumerate}[(i)]
\item
there is a unique $v'\in V'$ such that
$\Parent_{\tau}(v')\not\in V'$; and
\item
for each $v''\in V'$ there exist $h\in\NN^*$ and vertices
$v_1=v'$, $v_2,\dots,v_{h-1}, v_h=v''$ such that
$v_i=\Parent_{\tau}(v_{i+1})$ for all $1\leq i\leq h-1$.
\end{enumerate}
Then $V'$ defines a PRT $\tau'$ as follows:
\begin{align*}
\Root(\tau')=\Parent_{\tau}(v'),\
\Int(\tau')=V',\
\Leaves(\tau')=\left(\bigcup_{v\in V'}\Child(v)\right)\setminus V',
\end{align*}
and the parent function and the planar structure of
$\tau'$ are the restrictions of the parent function and
the planar structure of $\tau$. We call $\tau'$ a
\emph{subtree} of $\tau$, and write $\tau'\subseteq \tau$.
\end{lemma}

Let $\XX$ be an operation alphabet. A \emph{labelling}
of a nontrivial PRT $\tau$ is a map
$\x:\Int(\tau)\to\XX$ such that
$\Ar(\x(v))=\Ar(v)=|\Child(v)|$ for every
$v\in\Int(\tau)$. A \emph{nontrivial tree monomial} in
$\XX$ is a pair $T=(\tau,\x)$ consisting of a nontrivial
PRT $\tau$ and a labelling $\x$ of $\tau$. The tree
monomial associated with the trivial tree is the
\emph{trivial tree monomial}, denoted by
$1:=(\tau_0,\emptyset)$. The PRT $\tau$ is called the
\emph{underlying tree} of $T$, written
$\Tr(T):=\tau$. More generally, for a set $W$ of tree
monomials, put
$\Tr(W):=\{\tau:\tau=\Tr(T), T\in W\}$. The \emph{arity}
and \emph{weight} of a tree monomial $T=(\tau,\x)$ are
defined by $\Ar(T):=\Ar(\tau)$ and
$\wt(T):=\wt(\tau)$, respectively. Let $\TM$ denote the
set of tree monomials in $\XX$ together with the trivial
tree monomial.

\begin{definition}
\label{xxdef1.11}
Suppose $T=(\tau,\x)\in\TM$ and $\tau'$ is a subtree of
$\tau$. Then the tree monomial
$T':=(\tau',\x|_{\Int(\tau')})$ is called a
\emph{submonomial} of $T$. The tree monomial $T$ is said
to be \emph{divisible} by $T_1=(\tau_1,\x_1)\in\TM$ if
$\tau$ contains a subtree $\tau_1'$ isomorphic to $\tau_1$
via $\varphi:\tau_1'\to \tau_1$ and
$\x(v)=\x_1(\varphi(v))$ for all $v\in\Int(\tau_1')$.
\end{definition}

A \emph{tree polynomial} in $\XX$ with coefficients in
$\FF$ is an $\FF$-linear combination of tree monomials
having the same arity. The \emph{support} of a tree
polynomial $f$, denoted by $\Supp(f)$, is the set of all
tree monomials that occur in $f$ with nonzero
coefficients. The arity of $f$ is the common arity of the
tree monomials in $\Supp(f)$. For $n\geq 1$, let
$\TX(n)$ be the vector space of all tree polynomials of
arity $n$, and set $\TX(0)=0$. (In this paper we only
consider operation alphabets $\XX$ with
$\XX(0)=\emptyset$.) Put
$\TX:=\{\TX(n)\}_{n\geq0}$. To make $\TX$ into an operad,
we must define compositions of tree polynomials. We begin
with graftings of PRTs.

\begin{definition}
\label{xxdef1.12}
Let $\tau_1$ and $\tau_2$ be PRTs.
Let $l\in\Leaves(\tau_1)=\{1,2,\dots,\Ar(\tau_1)\}$.
We define a PRT $\tau_1\circ_l\tau_2$, called the result of
\emph{partial grafting} of $\tau_2$ to $\tau_1$ at $l$, as follows:
\begin{align*}
\Root(\tau_1\circ_l\tau_2)&:=\Root(\tau_1),\\
\Int(\tau_1\circ_l\tau_2)&:=\Int(\tau_1)\sqcup\Int(\tau_2),\\
\Leaves(\tau_1\circ_l\tau_2)&
:=(\Leaves(\tau_1)\setminus\{l\}) \sqcup\Leaves(\tau_2);
\end{align*}
the parent function and the planar structure on
$\tau_1\circ_l\tau_2$ are induced respectively
by those
of $\tau_1$ and $\tau_2$ with two exceptions: for the
only vertex $v\in\Child_{\tau_2}(\Root(\tau_2))$, define
$\Parent_{\tau_1\circ_l\tau_2}(v):=\Parent_{\tau_1}(l)$;
the total order needed by the planar structure puts $v$
in the place of $l$.
\end{definition}

Partial graftings of PRTs induce partial compositions of
tree monomials.

\begin{definition}
\label{xxdef1.13}
Given two tree monomials $T_1=(\tau_1,\x_1)$ and
$T_2=(\tau_2,\x_2)$, we define the \emph{partial
composition} $T_1\circ_lT_2$ for $1\leq l\leq \Ar(T_1)$
to be the tree monomial $T=(\tau,\x)$,
where $\tau=\tau_1\circ_l\tau_2$ and
\[
\x(v):=
\begin{cases}
    \x_1(v)&v\in\Int(\tau_1),\\
    \x_2(v)&v\in\Int(\tau_2).
\end{cases}
\]
\end{definition}

Extending the compositions of tree monomials by
multilinearity to the whole collection $\TX$ yields
\emph{partial compositions} of tree polynomials:
\[
\circ_i:\TX(n)\otimes \TX(m)\to \TX(n+m-1),
\alpha\otimes \beta\mapsto\alpha\circ_i\beta,\
1\leq i\leq n.
\]

The following lemma is straightforward.

\begin{lemma}
\label{xxlem1.15}
Equipped with the partial compositions defined above,
$\TX$ is the \emph{free reduced nonsymmetric operad generated by $\XX$}.
\end{lemma}

We now recall the notion of a presentation of a nonsymmetric operad
by generators and relations.

\begin{definition}
\label{xxdef1.16}
Suppose that an operad $\PP$ is the quotient of the free
nonsymmetric operad $\TX$ by some ideal $\II$, and that $\II$ is generated
by a subcollection $\mathcal{R}\subset \II$. We say that the
nonsymmetric operad $\PP$ is \emph{presented by generators $\XX$ and
relations $\mathcal{R}$}. We call $\PP$ \emph{finitely generated}
(resp. \emph{finitely presented})
if $\PP$ can be presented by a finite set $\XX$ of generators,
i.e., $\sqcup_{n\geq0} \XX(n)$ is a finite set
(resp. by a finite set $\XX$ of generators and a finite
dimensional subcollection $\mathcal{R}$ of relations).
\end{definition}

A family of total orders $\succ_n$ on $\TM(n)$, $n\geq0$,
is called a \emph{monomial order} on $\TM$ if the following
two conditions hold:
\begin{enumerate}[(i)]
\item
each $\succ_n$ is a well-order;
\item
each partial composition is strictly increasing in each
argument, i.e., if $T_0,T_0'\in \TM(m)$,
$T_1,T_1'\in \TM(n)$, and $1\leq i\leq m$, then
\begin{align*}
T_0\circ_i T_1\succ_{m+n-1} T_0'\circ_i T_1&\text{ if }
    T_0\succ_m T_0',\\
T_0\circ_i T_1\succ_{m+n-1} T_0\circ_i T_1'&\text{ if }
    T_1\succ_n T_1'.
\end{align*}
\end{enumerate}

 For each leaf $l$ of $\tau$, we record
the labels of internal vertices of the path from the root to
$l$, forming an associative word in alphabet $\XX$. The sequence of these
words, ordered by the planar structure on $\Leaves(\tau)$, is
called the \emph{path sequence} of the tree monomial~$T$,
denoted by $\Path(T)$.
Given a monomial order $>$ on $\XX^*$, the \emph{path extension} of
the monomial order on $\XX^*$ is defined  by using path sequences
of tree monomials as follows: Suppose $T,T'\in\TM$, $\Path(T)=(u_1,u_2,\dots,u_m)$
and $\Path(T')=(u'_1,u'_2,\dots,u'_n)$. We say $T>T'$ if either
$m>n$, or $m=n$ and there exists $1\leq i\leq m$ such that
$u_1=u'_1,u_2=u_2',\dots,u_{i-1}=u'_{i-1}, u_i>u_i'$.

  The path extension of a monomial order on $\mathcal{X}^*$  is an example of a monomial
order on $\TM$ in \cite{BD16}, see also
\cite[Section 3]{QXZZ23}. Throughout the article, we always use the path extension of a degree-lexicographic order on $\mathcal{X}^*$  for nonsymmetric operads.

Fix a monomial order on $\TM$. Suppose
\[
g=a_1U_1+a_2U_2+\dots+a_nU_n\in \TX
\]
with $n\geq 1$, $a_i\in \FF^*$, $U_i\in \TM$, and
$U_1>U_2>\cdots> U_n$. Then $U_1$ (respectively, $a_1$,
$a_1U_1$) is called the \emph{leading monomial}
(respectively, \emph{leading coefficient}, \emph{leading
term}) of $g$, denoted by $\lm{g}$ (respectively, $\lc(g)$,
$\lt(g)$). We call $g$ \emph{monic} if $\lc(g)=1$.

For $\GG\subseteq \TX$, put
$\lm{\GG}:=\{\lm g: g\in \GG\}$ and
\[
\Irr(\GG):=\{u\in \TM: u \text{ is not divisible by }\lm{g},\
\forall g\in \GG\}.
\]
A tree polynomial $f$ is \emph{reduced} with respect to
$\GG$ if $\Supp(f)\subseteq \Irr(\GG)$. The set $\GG$ is
\emph{self-reduced} if every $g\in \GG$ is monic and
reduced with respect to $\GG\setminus\{g\}$.

For an ideal $\II$ of $\TX$, the vector space
${\FF}\lm{\II}$ spanned by the leading monomials
$\lm{\II}$ is again an ideal, namely the ideal generated
by $\lm{\II}$; equivalently,
$\Id(\lm{\II})={\FF}\lm{\II}$.

\begin{definition}
\label{xxdef2.4}
Let $\II$ be an ideal of $\TX$. A subcollection $\GG$ of
$\II$ is called a \emph{\gsb} for $\II$ (or for the quotient
operad $\TX/\II$) if the ideal generated by $\lm{\GG}$
coincides with that generated by $\lm{\II}$, i.e.,
$\Id(\lm{\GG})=\Id(\lm{\II})$.
\end{definition}

Clearly, every ideal $\II$ of $\TX$ is a \gsb\ for
itself.

\begin{proposition}
\label{xxpro2.5}
Let $\II$ be an ideal of $\TX$ and $\GG\subseteq \II$.
Then $\GG$ is a {\gsb} for $\II$ if and only if
$\Irr(\GG)$ forms an $\FF$-basis for the quotient $\TX/\II$.
\end{proposition}

\subsection{A construction of a nonsymmetric operad from an $\NN$-graded algebra}
The following construction is taken from \cite[Construction 2.3]{QXZZ23}.
\begin{construction}
\label{xxcon2.2}
Let $A:=\oplus_{i\geq0} A_i$ be a connected $\NN$-graded algebra with unit
$1_A$, and set $\fm:=\oplus_{i\geq1} A_i$.
Define $\PP_A(0)=0$ and $\PP_A(n)=A_{n-1}$ for all
$n\geq1$. The compositions are defined as follows:
$$\begin{aligned}
\circ_i:\quad &\PP_A(m)\otimes \PP_A(n)\to \PP_A(n+m-1),\\
& \quad a_{m-1}\otimes a_{n-1}\mapsto \quad
\begin{cases}
    c a_{m-1} &a_{n-1}=c 1_A, c\in \FF,\\
    a_{m-1}a_{n-1} & a_{n-1}\in \fm, i=1,\\
    0 & a_{n-1}\in \fm, i\neq 1.
\end{cases}
\end{aligned}
$$
Then
$\PP_A:=\{\PP_A(n)\}_{n\geq 0}$ is a nonsymmetric operad with $\id:=1_A$. Moreover,
$A$ is finitely
generated as an algebra if and only if $\PP_A$ is finitely
generated as a nonsymmetric operad, and $\GK(\PP_A)=\GK(A)$ if~$A$ is finitely generated.
\end{construction}

The following lemma relates the primeness (resp. just-infiniteness) of the 
graded algebra $A$ to that of its associated nonsymmetric operad $\PP_A$.
\begin{lemma}\label{l2-1}
  In Construction~\ref{xxcon2.2},
  \begin{enumerate}[(i)]
  \item
  $A$ is prime if and only if~$\PP_A$ is prime;
  \item
  $A$ is just-infinite if and only if the nonsymmetric operad $\PP_A$ is just-infinite.
  \end{enumerate}
\end{lemma}
\begin{proof}
Let $\mathcal{I}_A = \{\mathcal{I}_A(n)\}_{n \geq 0}$ be an ideal of $\PP_A$. Define $I := {\mathop\oplus\limits_{n \geq 0}} I_n$, where $I_n = \mathcal{I}_A(n+1)$. Then $I$ is a graded ideal of $A$.
Conversely, let $I = {\mathop\oplus\limits_{n \geq 0}} I_n$ be a graded ideal of $A$. Define $\mathcal{I}_A := \{\mathcal{I}_A(n)\}_{n \geq 0}$ by setting $\mathcal{I}_A(0)=\{0\}$ and $\mathcal{I}_A(n) = I_{n-1}, n\ge 1$. Then $\mathcal{I}_A$ is an ideal of $\PP_A$.
By the construction of $\PP_A$,
$\mathcal{I}_A\circ \mathcal{J}_A=0$ if and only if $IJ=0$.  Hence $A$ is prime if and only if~$\PP_A$ is prime. 
This proves part (i). Since $\dim(A/I)=\dim(\PP_A/\mathcal{I}_A)$, it follows that $A$ is just-infinite if and only if the nonsymmetric operad $\PP_A$ is just-infinite. This proves part (ii).
\end{proof}

We are now ready to prove Theorem \ref{xxthm0.2}.
\subsection{Proof of Theorem \ref{xxthm0.2}}
\begin{proof}
 By  Remark \ref{r1.2},
 there exists a prime just-infinite
affine monomial algebra with Gelfand-Kirillov dimension $r$ for every nonzero real number $r\in R_{\GK}$.  Since every monomial algebra~$A$ (graded by the length of words) is connected graded, and thus satisfies the assumption in Construction \ref{xxcon2.2}, the result follows by  Construction \ref{xxcon2.2} and Lemma \ref{l2-1}.  
\end{proof}

\section{Symmetric operads}
\label{xxsec3}
In this section, we first recall the basic definitions and some known results, then prove Theorem \ref{xxthm0.3}, namely, Bergman's gap theorem for symmetric operads. Finally, we introduce a construction of a symmetric operad from an N-graded algebra, and use this construction to prove Theorem \ref{xxthm0.4}.
\subsection{Definition}
\label{xxsec3.1}
We recall the partial definition \cite[Section 5.3.4]{LV12}
of a symmetric operad.

\begin{definition}
\label{zzdef2.1}
An \emph{operad} consists of:
\begin{enumerate}
\item[(i)]
a sequence $\{\PP(n)\}_{n\geq 0}$ of right $\FF\SG_n$-modules,
whose elements are called \emph{$n$-ary operations},
\item[(ii)]
the {\it arity} of an element $\nu\in \PP(n)$ is defined to be
$\Ar(\nu)=n$,
\item[(iii)]
an element $1_{\PP}\in \PP(1)$ called the \emph{identity},   (we also denote $1_{\PP}$ by id),  
\item[(iv)]
for all integers $m\ge 1$, $n \ge0$, and $1\le i\le m$, a
\emph{partial composition map}
\[-{\circ}_{i}-\colon \PP(m) \otimes \PP(n) \to
\PP(m+n-1), \]
\end{enumerate}
satisfying the following axioms:
\begin{enumerate}
\item[(a)]
for $\theta\in \PP(n)$ and $1\leq i\leq n$,
$\theta\circ_i  1_{\PP} = \theta =1_{\PP} \circ_1 \theta;
$
\item[(b)]
for $\lambda \in \PP(l)$, $\mu\in \PP(m)$ and $\nu\in \PP(n)$,
\begin{align}
\label{E3.1.1}\tag{E3.1.1}
(\lambda   \circ_i  \mu) \circ_{i-1+j}  \nu
&=\lambda  \circ_i  (\mu \circ_j  \nu),
\quad 1\le i\le l, 1\le j\le m,\\
\label{E3.1.2}\tag{E3.1.2}
(\lambda   \circ_i  \mu) \circ_{k-1+m} \nu
&=(\lambda  \circ_k \nu) \circ_i  \mu,
\quad 1\le i<k\le l;
\end{align}
\item[(c)]
for $\mu\in \PP(m)$, $\phi\in \SG_m$, $\nu\in \PP(n)$ and $\sigma\in \SG_{n}$,
\begin{align}
\label{E3.1.3}\tag{E3.1.3}
\mu  \circ_i  (\nu \ast \sigma)= &(\mu  \circ_i  \nu)\ast \sigma',\\
\label{E3.1.4}\tag{E3.1.4}
(\mu\ast \phi)  \circ_i  \nu=
&(\mu  \underset{\phi(i)}{\circ} \nu)\ast \phi'',
\end{align}
where
\begin{equation*}
 \sigma'(j)=
\begin{cases}
j, & 1\leq j\leq i-1 \mbox{ or }  i+n\leq j\leq m+n-1 ;\\
\sigma(j-i+1)+i-1, & i \leq j\leq i+n-1.
\end{cases}
\end{equation*}
 and
\begin{equation*}
\phi''(j)=
\begin{cases}
\phi(j),     & 1\leq j<i  \mbox{ and } \phi(j)<\phi(i);\\
\phi(j)+n-1, & 1\leq j<i  \mbox{ and } \phi(j)>\phi(i);\\
\phi(i)+j-i, & i\leq j\leq i+n-1;\\
\phi(j-n+1), & i+n\leq j\leq m+n-1  \mbox{ and } \phi(j-n+1)<\phi(i);\\
\phi(j-n+1)+n-1, & i+n\leq j\leq m+n-1  \mbox{ and } \phi(j-n+1)>\phi(i).\\
\end{cases}
\end{equation*}
\end{enumerate}
\end{definition}

Let $\II$ and $\JJ$ be two subcollections of a symmetric  operad $\PP$.
Then $\II\circ \JJ$ is defined to be the $\SG$-submodule of~$\PP$ generated by
$x\circ_i y$ for all $x\in \II$, $y\in \JJ$ and $1\leq i\leq \Ar(x)$. An \emph{ideal} $\II$ of a symmetric operad $\PP$ is a
subcollection of $\PP$ such that $\II$ is an $\SG$-submodule of~$\PP$ and  for all
$f,g\in \PP$ and all $i, 1\leq i\leq \Ar(f)$,
if either $f\in \II$ or $g\in \II$, then $f\circ_i g\in \II$.

We define an almost $\AG$-trivial symmetric operad as follows.

\begin{definition}\label{defi-atri-operad}
Let $\PP$ be a symmetric operad and $n\geq 1$ be an
integer.
\begin{enumerate}
\item[(1)]
An element $\lambda\in \PP(n)$ is called
{\it $\AG$-trivial} (or $\AG\triv$) if
$\lambda\ast \sigma=\lambda$ for all
$\sigma\in \AG_n$.
\item[(2)]
$\PP$ is called {\it $\AG$-trivial} (or
$\AG\triv$) if elements in $\PP(n)$ are
$\AG$-trivial for all $n\geq 1$.
\item[(3)]
$\PP$ is called {\it almost $\AG$-trivial} (or
almost $\AG\triv$) if elements in $\PP(n)$
are $\AG$-trivial for all $n\gg 0$.
\end{enumerate}
\end{definition}

\subsection{Bergman's gap theorem for symmetric operads}
\label{sec3.2}
In this subsection, we begin by recalling some preliminaries on modules over symmetric groups.

\begin{lemma} [\cite{Di08}]
\label{zzlem1.3}
Let $n\geq 9$. Suppose $M$ is a simple right $\SG_n$-module
of dimension $<n-2$. Then $M$ is one dimensional.
\end{lemma}

See also \cite[Theorem 1.1]{Wag76} and \cite[Theorem 1.1]{Wag77}
for related results.
It is well known that for $n \geq  2$ the 1-dimensional $\SG_n$-modules are
the trivial module  $\triv$ and the sign module $\sign$ (equal if ${\rm{char}}\;\FF =2 $.)

\begin{lemma}\cite{LQXZ26}\label{lem-exte}
Suppose ${\rm{char}}\;\FF =p $ and $n\geq 5$.
\begin{enumerate}
\item[(1)]
If $p\neq 2$, then $\Ext^1_{\FF\SG_n}(M,N)=0$ for all
$M,N\in \{\triv, \sign\}$.
\item[(2)]
If $p=2$, then $\triv=\sign$ and $\Ext^1_{\FF\SG_n}
(\triv,\triv)=\FF$.
\item[(3)]
Suppose $p=2$. If~$0\to \triv\to E\to \triv\to 0$
is a short exact sequence, then the $\AG_n$-action on $E$
is trivial.
\end{enumerate}
\end{lemma}
 By Lemma~\ref{lem-exte}(2), we denote by $\extn$  the 2-dimensional indecomposable right $\SG_n$-module
corresponding to an arbitrary fixed nonzero element in
$\Ext^1_{\FF \SG_n}(\triv, \triv)$.  Now we further study right $\SG_n$-modules.
\begin{proposition}
\label{zzpro1.4}
Let $M$ be a right $\SG_n$-module of dimension
$<n-2$ with~$n\geq 9$.
\begin{enumerate}
\item[(1)]
Suppose ${\rm{char}}\;\FF \neq 2$. Then $M$ is a direct sum of copies of $\triv$
and $\sign$. As a consequence, $M(1-g)=0$ for all $g\in \AG_n$.
\item[(2)]
Suppose ${\rm{char}}\;\FF=2$. Then $M(1-g)=0$ for all $g\in \AG_n$. As a
consequence, $M$ is a direct sum of copies of $\triv$ and
$\extn$.
\end{enumerate}
\end{proposition}

\begin{proof} (1) By Lemma \ref{zzlem1.3}, $M$ has a composition
series such that the composition factors consist of $\triv$ and $\sign$ only. By
Lemma~\ref{lem-exte}(1), $M$ is a direct sum of copies of
$\triv$ and $\sign$. Since $\triv(1-\sigma)=\sign(1-\sigma)=0$ for all
$\sigma\in \AG_n$, the consequence follows.

(2)  By Lemma \ref{zzlem1.3}, $M$ has a composition series
such that the composition factors consist of $\triv$ only. We prove the assertion by induction
on the dimension of $M$. If~$\dim M=1$, it is trivial. Now assume
that the assertion holds for all $M'$ with~$\dim M'\leq m-1$ and
let $M$ have dimension $m$. Let $M_0$ be a 1-dimensional submodule
with basis element $x_1$  and let $\{\bar y_1,\cdots,\bar y_{m-1}\}$ be a basis of $M/M_0$ with all~$y_i\in M$. By the induction hypothesis,
$\AG_n$-actions on $M_0$ and $M/M_0$ are trivial. Therefore,
for every $\sigma\in \AG_n$, we have
$$\begin{aligned}
x_1\ast \sigma &=x_1,\\
y_i\ast \sigma &=y_i+f_i(\sigma) x_1.
\end{aligned}
$$
It is easy to see that each $f_i$ is a group homomorphism from
$\AG_n$ to $(\FF,+)$. Since $\AG_n$ is simple, $f_i=0$ for all
$i$. This means that the $\AG_n$-action on $M$ is trivial, as required.

Now $M$ is a right module over $\FF (\SG_n/\AG_n)$. As a module
over $\FF (\SG_n/\AG_n)$, $\extn$ is injective. This
implies that $M$ is a direct sum of copies of $\triv$ and $\extn$.
\end{proof}

Let $\PP$ be a symmetric operad and let $w$ be an  integer $\geq 2$.
Recall from \cite{LQXZ26} that the suboperad $\PP_{\{w\}}$
of $\PP$ is defined as
\begin{align*}
\PP_{\{w\}}(n)=\begin{cases}
\FF 1_{\PP} & n=1,\\
0& 2\leq n\leq w-1,\\
\PP(n) & n\geq w.\end{cases}
\end{align*}
 Clearly, we have
$$\GK(\PP)=\GK(\PP_{\{w\}}).$$
We recall the following result, which is \cite[Lemma~1.4]{LQXZ26} and remains valid for nonsymmetric operads.
\begin{lemma}\label{Pw-fg}
Let $\PP$ be a locally finite symmetric operad and let $w\geq 2$ be an integer. Then
$\PP$ is finitely generated if and only if so is $\PP_{\{w\}}$.
\end{lemma}

Recall that all  operads are assumed to be locally finite.  We say that an operad $\PP$ has {\it sub-quadratic growth} if
$$\limsup_{n\to\infty}
\frac{\sum_{i=0}^n \dim \PP(i)}{n^2}
=0.$$
Clearly, if $\GK(\PP)<2$, then $\PP$ has
sub-quadratic growth.
 By Bergman's gap
theorem for finitely generated symmetric operads (Theorem \ref{zzthm-new-2.1}),
 the converse holds as well.
The proof of Theorem~\ref{zzthm-new-2.1} involves
both symmetric and
nonsymmetric operads.

\begin{theorem}
\label{zzthm-new-2.1}
Let $\PP$  be   a finitely generated symmetric operad that
has sub-quadratic growth. Then $\GK(\PP)\leq 1$.
\end{theorem}

By Lemma~\ref{Pw-fg}, $\PP_{\{w\}}$ is finitely generated. Moreover, $\GK(\PP)=\GK(\PP_{\{w\}})$.   So we can
assume $\PP=\PP_{\{w\}}$ for some $w\geq 2$. In particular,  $\PP(0)=0$ and $\PP(1)=\FF$. Let $\VV$ be a finite
dimensional $\SG$-module that generates $\PP$ as a symmetric
operad. Then $\VV\subseteq \sum_{i=2}^t \PP(i)$ where $t$ is the
largest arity of nonzero elements in $\VV$. Without loss of
generality, we can assume that $\VV=\sum_{i=2}^t \PP(i)$. When the $\SG$-action is forgotten, $\PP$ becomes a connected nonsymmetric operad (which is not necessarily finitely generated by  $\VV$ as a nonsymmetric operad).
Let $\QQ$ be the nonsymmetric suboperad
of $\PP$ generated by $\VV$. Note that $\QQ\subseteq \PP$ and that
$f\ast \sigma$ could be outside of $\QQ$ for $f\in \QQ(n)$ and
$\sigma\in \SG_n$. By the equivariance axiom (Definition \ref{zzdef2.1} (c))
of a symmetric operad, we have
$$
\QQ(n)\subseteq \QQ(n)\ast (\FF   \SG_n)=\PP(n)
$$
for all $n$.

Given two subcollections $\VV_1$ and $\VV_2$ of $\QQ$, let $\VV_1
\circ_{ns} \VV_2$ be the subcollection of $\QQ$
spanned by all elements of the form $v \circ_i w$ for $v\in \VV_1$,
$w\in \VV_2$ and $1\leq i\leq \Ar(v)$. (This is slightly different
from $\VV_1\circ \VV_2$ for subspaces $\VV_1$ and $\VV_2$ in a
symmetric operad.) Given
a subcollection $\WW$ of $\QQ$, let $\WW^0=(0,\FF  ,0,0,\dots)$,
and inductively, let $\WW^m=\WW^{m-1}\circ_{ns} \WW$ for $m\geq1$.

 If $\PP$ has sub-quadratic growth, then so does $\QQ$. The
following lemma says that we can apply \cite[Theorem 5.12]{QXZZ23} to $\QQ$.

\begin{lemma}
\label{zzlem-new-2.2}
We continue with the notation established above.
\begin{enumerate}
\item[(1)]
For all fixed integers $a_1,a_2, a_3>1 $, there exists
$b_1\geq a_1$ such that
$$\dim \PP(n)< \frac{1}{a_3} n$$
for all $b_1< n\leq b_1+a_2$.
As a consequence, the assertion
holds for $\QQ$ as well.
\item[(2)]
There is an integer $d\geq 3$ such that
$$\dim \left( \left(\sum_{i=0}^d \VV^i\right)/
\left(\sum_{i=0}^{d-1} \VV^i\right)\right) \leq d-3.$$
As a consequence, $\GK(\QQ)\leq 1$.
\item[(3)]
If the right $\AG_n$-action on $\QQ(n)$ is trivial for
$n\gg 0$, then $\GK(\PP)\leq 1$.
\item[(4)]
If the right $\AG_n$-action on $\QQ(n)$ is trivial for
$n\gg 0$, then $\PP(n)=\QQ(n)$ for~$n\gg 0$.
Consequently, $\PP$ is finitely generated as a nonsymmetric
operad.
\end{enumerate}
\end{lemma}

\begin{proof} (1) Suppose to the contrary that the assertion fails.
Then for each $m\geq 1$ and for every~$b_1=a_1+ma_2$, there is an integer~$d$ between~$b_1+1=a_1+ma_2 +1$ and $b_1+a_2=a_1+(m+1)a_2$ such that
$\dim \PP(d)\geq \frac{1}{a_3} d> \frac{1}{a_3} b_1
\geq \frac{a_2}{a_3} m$.  For every $n\gg 0$, let
$M=\lfloor \frac{n-a_1}{a_2} \rfloor-1$. Then $n\geq (M+1)a_2+a_1$.
Thus, for every $n\gg 0$, we have
$$\begin{aligned}
\sum_{i=0}^{n} \dim \PP(i)
&\geq \sum_{m=1}^{M} \left(\sum_{d=a_1+ma_2+1}^{a_1+(m+1)a_2}
\dim \PP(d)\right)
 \geq \sum_{m=1}^{M} \frac{a_2}{a_3} m&\\
&\geq \frac{a_2}{2a_3}M(M+1)\sim \frac{1}{2a_2a_3} n^2.&
\end{aligned}
$$
This contradicts the hypothesis that $\PP$ has sub-quadratic
growth. Therefore the assertion follows. The consequence is clear since $\QQ\subseteq \PP$.

(2)
Note that $\QQ$ (as a nonsymmetric suboperad of $\PP$) has sub-quadratic growth:
 Since $V$ lies in arities $2, \dots, t$, we have $V^i \subseteq \bigoplus_{n \le (t-1)i+1} \QQ(n)$, so $\dim \sum_{i \le d} V^i \le \sum_{n \le (t-1)d+1} \dim \QQ(n) = o(d^2)$. 
By replacing $\PP(n)$ by
$(\sum_{i=0}^d \VV^i)/(\sum_{i=0}^{d-1} \VV^i)$
in the proof of part (1) (that is, by a similar reasoning as that in part (1)),
 one obtains  
$\dim \left( (\sum_{i=0}^d \VV^i)/(\sum_{i=0}^{d-1} \VV^i)\right) \leq
\frac{1}{2} d$ for some $d>6$ by taking $a_1=6$ and~$a_3=2$.  The
assertion follows from the fact that $\frac{1}{2} d< d-3$.
The consequence follows from \cite[Theorem 5.12]{QXZZ23}.

(3) If the right $\AG_n$-action on $\QQ(n)$ is trivial, then,
for every~$\sigma\in \SG_n\setminus \AG_n$, we have
\begin{equation}
\label{E3.8.1}\tag{E3.8.1}
\PP(n)=\QQ(n)\ast (\FF   \SG_n)
=\QQ(n)\ast (\FF  \AG_n+\FF   \AG_n \sigma)
=\QQ(n)+\QQ(n)\ast \sigma
\end{equation}
which implies that
$$\dim \QQ(n)\leq \dim \PP(n)\leq 2 \dim \QQ(n).$$
Since the above inequalities hold for $n\gg 0$, we have
$\GK(\PP)=\GK(\QQ)\leq 1$.

(4) Without loss of generality, we can assume that $\PP$ is
generated by an $\SG$-module $\VV$ with arities between 2
and $t$. For every tree monomial $T\in \QQ(n)$ with $n \geq 2$, 
choose an internal vertex
of $T$ all of whose inputs are leaves, labelled by $x \in \VV$ of arity $\geq 2$. Assume that the   first two inputs of~$x$ are
$k, k + 1$. Since $\VV$ is an $\SG$-module, $x \ast (12) \in  \VV$, and by \eqref{E3.1.3} the element $T \ast (k, k + 1) $  is
obtained from $T$ by replacing $x$ by $x \ast (12)$.
In particular, for $\sigma_T=(k,k+1)$, we have $T\ast \sigma_T \in \QQ(n)$.
Since the right $\AG_n$-action on $\QQ(n)$ is trivial for $n\gg 0$,  for every tree monomial $T\in \QQ(n)$ and every~$\sigma\in \SG_n\setminus \AG_n$, we have
$T\ast \sigma = T\ast \sigma_T \in \QQ(n)$ when $n\gg 0$.
Noting that every element in $\QQ(n)$ is a linear combination
of tree monomials, we know that $\QQ(n)\ast \sigma \subseteq \QQ(n)$ for every~$\sigma\in \SG_n\setminus \AG_n$ and $n\gg 0$.
By \eqref{E3.8.1}, $\PP(n)=\QQ(n)$ when $n\gg 0$.
The consequence is clear.
\end{proof}

Let $\XX$ be an operation alphabet and $\TM$ the set of tree monomials over $\XX$.
Recall that a tree monomial~$v\in \TM$ is said to be \emph{single-branched} if it is of the form
\[
v=x_1\circ_{i_1}\bigl(x_2\circ_{i_2}(\cdots(x_{n-1}\circ_{i_{n-1}}x_n)\cdots)\bigr),
\]
where~$x_{1},\dots,x_{n}\in \XX$.
A single-branched tree monomial $v$ as above is called \emph{rightmost-directed} if
\[
i_p=\Ar(x_p)\quad\text{for every }1\le p\le n-1.
\]
A single-branched tree monomial
\[
v=x_1\circ_{i_1}\bigl(x_2\circ_{i_2}(\cdots(x_{n-1}\circ_{i_{n-1}}x_n)\cdots)\bigr)
\]
is called \emph{periodic} if there exists a positive
integer $p<n$ such that $x_j=x_{j+p}$ for all
$1\leq j\leq n-p$ and $i_{j'}=i_{j'+p}$ for all
$1\leq j'\leq n-p-1$. The integer $p$ is called a
\emph{local period} of $v$ and the smallest local period
of $v$ is called the \emph{minimal period} of $v$.

By Lemma \ref{zzlem-new-2.2}, to prove Theorem~\ref{zzthm-new-2.1},  it suffices to show that the right~$\AG_n$-action on $\QQ(n)$ is trivial for $n\gg 0$.
Part (1) of the following
proposition is an intermediate step. Recall that we use  the path extension of a degree-lexicographic order on $\mathcal{X}^*$, which is a monomial order on $\TM$ introduced in Section~\ref{xxsec2}, see also \cite[Section 3]{QXZZ23}.

\begin{proposition}
\label{zzpro-new-2.3}
Suppose $\PP$ is a finitely generated
symmetric operad that has sub-quadratic growth.
Let $\VV=\FF\XX$ be a finite
dimensional $\SG$-module that generates $\PP$ as a symmetric
operad, and let $t$ be the largest arity of nonzero elements in $\VV$. Let $\QQ$ be the nonsymmetric operad generated by~$\VV$ and assume that $\QQ=\TX/\II$.
\begin{enumerate}
\item[(1)]
For all fixed integers $a_1,a_2>1 $, there is an integer~$b_1\geq a_1$
such that the right $\AG_n$-action on $\QQ(n)$ is trivial
for all $b_1< n\leq b_1+a_2$.
\item[(2)]
There are integers $N,M,w$, depending only on $\PP$, such that
if $T\in\Irr(\II)$ with $\Ar(T)\geq N$ then
$T$ has the form
\begin{equation}\label{E3.9.1}\tag{E3.9.1}
T= v_1 \circ_{i_1} ( v \circ_{i_2} (x\circ_j  v_3)),
\end{equation}
where $v_1$ and $v_3$ are tree monomials with $M< \Ar(v_1), \Ar(v_3)\leq M+t$, $x\in \XX$, $1\leq j\leq \Ar(x)$, $v_2:=v \circ_{i_2} x$  is
single-branched and periodic of period $w$;
\item[(3)]
In statement (2), we can always replace
$(M,N)$ by $(M', N+2(M'-M))$ for every $M'>M$.
\end{enumerate}
\end{proposition}

\begin{proof} (1) We can always assume that $b_1\geq 9$.
By Lemma \ref{zzlem-new-2.2}(1), taking $a_3=2$, we have
$\dim \PP(n)<\frac{1}{2} n< n-2$ for all $b_1< n \leq b_1+a_2$.
By Proposition \ref{zzpro1.4}, the right $\AG_n$-action on
$\PP(n)$ is trivial. Therefore, the right $\AG_n$-action on
$\QQ(n)$ is trivial for all $b_1< n\leq b_1+a_2$.

(2)  By Lemma
\ref{zzlem-new-2.2}(2) and  by the proof of \cite[Lemma 5.11]{QXZZ23}, 
there are positive integers~$N_1,M_0\geq 2$, such that for every~$n\geq N_1$, for every  $T\in\Irr(\II)$ with $\wt(T)=n\geq N_1$,
$T$ has a decomposition   $T= T_1\circ_{q_1}
(T_2 \circ_{q_2}T_3)$,   such that
$\wt(T_1),\wt(T_3)\leq M_0$ and $T_2$
is single-branched. Then by \cite[Claim 5.6]{QXZZ23} and by  Lemma
\ref{zzlem-new-2.2}(2), we may assume that $T_2=T_{21}\circ_{q_1^\prime}(T_{22}\circ_{q_2^\prime}T_{23})$, where $\h(T_{21})<d$, $\h(T_{23})<d$ and $T_{22}$ is periodic of period $<d$. In particular,  $T_{22}$ is periodic of period $d!$, which  depends only on $\PP$. Let $M_1=M_0+d$, 
$v_1^{\prime}=T_1\circ_{q_1}T_{21},$ $v_2^{\prime}=T_{22}=v^\prime \circ_{j_2'} y$.  Then~$v_2^\prime$
is single-branched and periodic of period $w:=d!$.
It follows that 
$T$ has a decomposition   \begin{equation}\label{E3.9.2}\tag{E3.9.2}
T= v_1^\prime \circ_{j_1}
(v^\prime \circ_{j_2'} (y\circ_{j_2''} v_3^\prime)),
\end{equation}
such that
$\wt(v_1^\prime),\wt(v_3^\prime)\leq M_1$,   $y\in \XX$ and  $v_2^\prime:=v^\prime \circ_{j_2'} y$
is single-branched and periodic of period $w$ (depending only on $\PP$).
 
 Since  $t$ is the largest arity of nonzero elements in $\VV$, we have~$\Ar(v_1^\prime),\Ar(v_3^\prime)\leq M_1t$ and
$\wt(v_2^\prime)\geq n-2M_1$.
By enlarging $N_1$ if necessary, we may assume $N_1 \ge 2M_1 + w + 3$.
Take $M = M_1 t - t$ and choose $N$ sufficiently large such that $N \ge \max\{N_1 t + 2M_1 t^2, 2M + (w+6)t\}$.
So for $T\in \Irr(\II)$ such that $\Ar(T) \ge N$, we have 
$$\wt(T)=n \ge \frac{1}{t}\Ar(T) \ge \frac{N}{t} \ge \max\{N_1  + 2M_1 t, 2M_1 + w + 4\} ,$$ and thus $T$ has a   decomposition  as in \eqref{E3.9.2}.  

If $\Ar(v_3^\prime)\leq M$,
define a new decomposition of $T$ by moving
the element~$y$ on the
top of $v_2^\prime$ to the bottom of $v_3^\prime$, i.e.,  define $v_3^{\prime\prime}
=y\circ_{j_2^{\prime\prime}} v_3^{\prime}$. Then $T=v_1^\prime \circ_{j_1}
(v^{\prime} \circ_{j_2^\prime} v_3^{\prime\prime})$ and
$\Ar(v_3^\prime)<\Ar(v_3^{\prime\prime})\leq\Ar(v_3^\prime)+t$. Since~$v^{\prime}$ is single-branched, 
we can continue this procedure until, in the new decomposition,
$M<\Ar(v_3^{\prime\prime})\leq M+t$. In a similar way, we
can define $v_1^{\prime\prime}$ such that
$M<\Ar(v_1^{\prime\prime})\leq M+t$. So we obtain a
decomposition as required.

(3) It follows from the reasoning of part (2) that we can increase the arities of~$v_1$ and~$v_3$ in the expression~$T= v_1 \circ_{i_1} ( v \circ_{i_2} (x\circ_j  v_3)) $ by moving the bottom of $v_2:=v\circ_{i_2}x $ to $v_1$ and moving the top of $v_2 $ to  $v_3$.
So the result follows.
\end{proof}
\subsection{Proof of Theorem \ref{xxthm0.3}}
Here we prove Theorem \ref{zzthm-new-2.1}, which implies Theorem \ref{xxthm0.3}.
\begin{proof}[Proof of Theorem \ref{zzthm-new-2.1}]
By Lemma \ref{zzlem-new-2.2}(3), it remains to show that the right
$\AG_n$-action on $\QQ(n)$ is trivial for $n\gg 0$. We write
$\QQ$ as a quotient operad ${\mathcal T}(\XX)/\II$, where $\VV=\FF\XX$
is a subcollection of $\PP$. So there is an
$\SG_n$-action on $\VV(n)$.
Each element in $\QQ(n)$ is a linear combination of tree monomials $T\in \Irr(\II)\subseteq \TM$.

Let $T=v_1 \circ_{i_1} ( v \circ_{i_2} (x\circ_j  v_3))$ be as in~\eqref{E3.9.1} and let~$a_1=M$, $a_2=(w+2)t$. By Proposition \ref{zzpro-new-2.3}(1),
there is an integer~$b_1\geq a_1=M$ such that the right $\AG_n$-action on
$\QQ(n)$ is trivial for all~$b_1<n\leq b_1+a_2$. By Proposition
\ref{zzpro-new-2.3}(3), if~$M$ is smaller than $b_1$, we can replace~$(M,N)$ by $(b_1, N+2(b_1-M))$. Therefore, we can further assume that~$M=b_1$ and thus the right $\AG_n$-action on $\QQ(n)$ is trivial for all~$M< n \leq M+(w+2)t$.

We claim that
\begin{equation}\label{E3.7.1}\tag{E3.7.1}
T\ast \sigma=T
\end{equation}
for each tree monomial $T$
considered as an element in~$\QQ(n)$ and~$\sigma\in \AG_n$ with $n\gg 0$.

Recall that
$\AG_n$ is generated by 3-cycles
$\{\sigma_k:=(k,k+1,k+2)\}_{k=1}^{n-2}$ for  $n\geq 3$. So it suffices to prove the claim for~$\sigma=\sigma_k$, $1\leq k\leq n-2$.

We first show that
\begin{equation}\label{E3.7.2}\tag{E3.7.2}
T=\sum_{T_i\in \Irr(\II)}k_iT_i\ast \tau_{i}\in \PP,
\end{equation}
 where each $T_i $ is smaller or equal to $T$ (with respect to the path extension of a degree-lexicographic order on $\mathcal{X}^*$  for $\QQ$),
$k_i\in \FF$, $\tau_{i}\in \SG_n$ and the right $\AG_n$-action on every $T_i$ is trivial.

\textbf{Case 1}:
Suppose~$T=v_1\circ_{\Ar(v_1)}(v\circ_{\Ar(v)} (x\circ_{j}v_3))$,  where $x\in \XX$, $1\leq j\leq \Ar(x)$, and~$v_2=v\circ_{\Ar(v)} x$ is
rightmost-directed.
Then the action of $\sigma_k$ will not involve~$v_3$ and~$v_1$  simultaneously.
If $\sigma_k$ acts on a sub-tree monomial of~$T$  involving~$v_1$ (or $v_3$) and a sub-tree monomial of $v_2$ with weight~$\leq 2$, then $\sigma_k$ acts on a sub-tree monomial of $T$ which
has arity between~$M+1$ and~$M+3t$; If $\sigma_k$ acts on a sub-tree monomial of~$T$  involving only a sub-tree monomial of $v_2$ with weight~$\leq 3$, then $\sigma_k$ acts on a sub-tree monomial of~$v_2$ which
has arity between~$M+1$ and~$M+3t$ because $v_2$ is single-branched.
Note that 
 $b_1<M+1<M+3t \leq M+(w+2)t=b_1+a_2$.
So we have $T\ast \sigma_k=T$.
In particular, $T=T$ is already of the desired form.

\textbf{Case 2}:
Suppose $T=v_1 \circ_{i_1} ( v \circ_{i_2} (x\circ_j  v_3))$ is not of the form described in Case~1.
Since~$v\circ_{i_2}x$ is single-branched, we may assume that $v_1\circ_{i_1}(v\circ_{i_2}x)= (v_1\circ_{i_1} u)\circ_{i_1'} v_2'$  for some sub-tree monomial $u$ of $v\circ_{i_2}x$
such that $v_1'':=v_1\circ_{i_1} u$ is of the smallest possible weight satisfying~$i_1'\neq \Ar(v_1'')$. Define~$m=\Ar(v_1'')$. Since~$v\circ_{i_2}x$ is single-branched with large enough weight  and periodic with period~$w$,  we deduce that~$\wt(v_1)\leq \wt(v_1'')\leq \wt(v_1)+(w+1)$ by the choice of~$v_1''$.   It follows that
$$T= v_1 \circ_{i_1} ( v \circ_{i_2} (x\circ_j  v_3))
=v_1''\circ_{i_1'}(v_2'\circ_{j_1} v_3) $$
and
$$b_1<\Ar(v_1)\leq \Ar(v_1'')\leq \Ar(v_1)+(w+1)t\leq M+(w+2)t=b_1+a_2. $$
 So by Proposition~\ref{zzpro-new-2.3}(1), the right $\AG_m$-action on
$v_1''$ is trivial. 
Moreover, by the choice of~$u$, we have   $m> i_1'$. Let~$\phi\in \AG_m$ such
that $\phi(i_1')=m$. Since $v_1''=v_1''\ast \phi$, we have
$$T=(v_1''\ast \phi)\circ_{i_1'}(v_2'\circ_{j_1} v_3)
=[v_1''\circ_{\phi(i_1')}(v_2'\circ_{j_1} v_3)]\ast \phi''
=[v_1''\circ_{m}(v_2'\circ_{j_1} v_3)]\ast \phi''$$
for some $\phi''\in \SG_n$, where the second equation
follows from \eqref{E3.1.4}.
As an element in~$\QQ$, $T':=v_1''\circ_{m}(v_2'\circ_{j_1} v_3)$ is
smaller than $T$ since $i_1'< m$:
Since $T$ and $T^\prime$
have the same arity, their path sequences agree in the first  $i_1^{\prime}-1$ entries, and the $i_1^{\prime}$-th path
word of $T$ is a proper extension of that of $T^{\prime}$.
Rewrite~$T'$ as a linear combination of smaller elements $T_i''$ of the form as in Proposition~\ref{zzpro-new-2.3}(2). If some~$T''$ is of the form in Case~1, then we have~$T''\ast \sigma=T''$ for every~$\sigma\in \AG_n$;
If some $T_i''$ is still not of the form in Case 1, we continue the above two processes, which must finally terminate because the monomial order is a well-order. Therefore, \eqref{E3.7.2} holds.

Therefore, for every~$\sigma\in \AG_n$, we have
$$T\ast \sigma 
=\sum_{T_i\in \Irr(\II)}k_iT_i\ast \tau_{i}\ast \sigma 
=\sum_{T_i\in \Irr(\II)}k_iT_i\ast (\tau_{i} \sigma \tau_{i}^{-1})\ast \tau_{i}
=\sum_{T_i\in \Irr(\II)}k_iT_i\ast \tau_{i}
=T,$$
which proves the claim.  Theorem \ref{zzthm-new-2.1} follows immediately by this claim and by Lemma~\ref{zzlem-new-2.2}(3).
\end{proof}

In particular,  we have the following result.
\begin{theorem}
\label{zzthm-new-2.4}
Let $\PP$  be a finitely generated symmetric operad.
\begin{enumerate}
\item[(1)]
If~$\PP$ has sub-quadratic growth, then
$\GK(\PP)\leq 1$ and $\PP$ is almost $\AG\triv$.
\item[(2)]
If $\GK(\PP)=1$, then $\PP$ is almost $\AG\triv$.
\end{enumerate}
\end{theorem}

\begin{proof} (1) By Theorem~\ref{zzthm-new-2.1}, $\GK(\PP)\leq 1$.  Moreover, for all~$f\in \QQ(n)$, $\sigma\in \SG_n\setminus \AG_n$ and~$\phi\in \AG_n$ with $n\gg 0$,  by  \eqref{E3.7.1} in the proof of
Theorem \ref{zzthm-new-2.1}, we have
 $$
(f\ast \sigma)\ast \phi= f\ast (\sigma\circ \phi\circ \sigma^{-1}) \ast \sigma=f\ast \sigma.
$$
By~\eqref{E3.8.1},  $\PP$ is almost $\AG\triv$.

(2) This is an immediate consequence of part (1).
\end{proof}

\subsection{A construction of a symmetric operad from an $\NN$-graded algebra}
\label{xxsec3.2}
\label{xxsec2.2}
The following construction is taken from \cite[Construction 8.1]{QXZZ23}.
\begin{construction}
\label{xxcon3.2}

Let $A:=\oplus_{i\geq0} A_i$ be a connected $\NN$-graded algebra with unit
$1_A$, and set $\fm:=\oplus_{i\geq1} A_i$.
We let $C_n$ be the cyclic group
of order $n$ and elements in $C_n$ are denoted by $\{1,\dots,n\}$.

Let $\SO_A(0)=0$ and $\SO_A(n)=A_{n-1}\otimes \FF C_n$ for all
$n\geq 1$. Elements in $\SO_A(n)$ are $\FF$-linear combinations
of $(a,i)$ where $a\in A_{n-1}$ and $1\leq i\leq n$. The $\SG$-action
on $\SO_A(n)$ is determined by
$$(a,i)\ast \sigma=(a, \sigma^{-1}(i))$$
for all $\sigma \in \SG_n$.

Define partial compositions as follows, for $1\leq s\leq m$,
$$\begin{aligned}
\circ_s: \quad & \quad \SO_A(m)\otimes \SO_A(n)\to \SO_A(n+m-1),\\
&\quad (a_{m-1}, i)  \otimes (a_{n-1}, j) \mapsto
\begin{cases}
(c a_{m-1}, i) &a_{n-1}=c1_A, c\in \FF,\\
(a_{m-1}a_{n-1}, i+j-1) & a_{n-1}\in \fm, s=i,\\
0 & a_{n-1}\in \fm, s\neq i.\end{cases}
\end{aligned}
$$
Then $\SO_A:=\{\SO_A(n)\}_{n\geq 0}$
is a symmetric operad with $\id=(1_A,1)$. Moreover,
$A$ is finitely generated if and only if $\SO_A$ is finitely generated as a symmetric operad, and $\GK(\SO_A)=\GK(A)+1$ if $A$ is a finitely generated,
infinite-dimensional, connected graded algebra.
\end{construction}

To prove Theorem \ref{xxthm0.4}, we first establish a general criterion for the primeness of a symmetric operad.
\begin{lemma}\label{p-c}
  Let~$\PP$ be a symmetric operad. Then~$\PP$ is prime if and only if for all nonzero elements~$f,g\in \PP$, there exists an element~$h\in \PP$ such that one of the following statements holds: \\
\ITEM1 there exist positive integers~$i$ and~$j$ such that~$f\circ_{i}(h\circ_j g)\neq 0$; \\
\ITEM2 there exist positive integers~$i$ and~$j$ with~$i<j$ such that~$(h\circ_{j}f)\circ_{i} g \neq 0$ or~$(h\circ_{j}g)\circ_{i} f \neq 0$.
\end{lemma}

\begin{proof}
    Assume that~$\PP$ is prime.  Let~$\mathcal{I}$ and~$\mathcal{J}$ be the ideals of~$\PP$ generated by~$f$ and~$g$ respectively.
   Then ~$\mathcal{I}\circ \mathcal{J}\neq 0$. Note that~$\mathcal{I}$ as a right $\SG$-module is spanned by elements of the form
    $$u:=f'\circ_{i'}(f\circ(f_1,\ \dots, f_t)), $$
    where~$f', f_1,\dots,f_t\in \PP$.
    Similarly, $\mathcal{J}$ as a right $\SG$-module  is spanned by elements of the form
    $$v:=g'\circ_{j'}(g\circ(g_1,\ \dots, g_s)), $$
    where~$g', g_1,\dots,g_s \in \PP$.
    Since~$\mathcal{I}\circ \mathcal{J}\neq 0$, there exists a positive integer~$q$ such that~$u\circ_q v\neq 0$ for some elements~$u$ and~$v$ of the form described above. It follows that either \ITEM1 or \ITEM2 holds.

    Conversely, for all nonzero ideals~$\mathcal{I},\mathcal{J}$ of~$\PP$, assume that~$f\in \mathcal{I}$ and~$g\in \mathcal{J}$.  Obviously, $\mathcal{I}\circ \mathcal{J}$ contains all elements of the forms $f\circ_{i}(h\circ_t g)$, $(h\circ_{j}f)\circ_{i} g$, and $(h\circ_{j}g)\circ_{i}f$, $i<j$. Since either (i) or (ii) holds, we have~$\mathcal{I}\circ \mathcal{J}\neq 0$, namely, $\PP$ is prime.
\end{proof}

Applying the criterion of Lemma \ref{p-c} to our specific construction, we relate the primeness of the graded algebra
$A$ to that of its associated symmetric operad $\SO_A$.

\begin{lemma}\label{l3-4}
In Construction~\ref{xxcon3.2}, $A$ is prime if and only if~$\SO_A$ is prime.
\end{lemma}

\begin{proof}
  Suppose that $A$ is prime.
  For all nonzero homogeneous elements~$f=\sum_{1\leq i\leq n}(a_i,i)$ and~$g=\sum_{1\leq j\leq m}(b_j,j)$ in~$\SO_A$, assume that~$a_p\neq 0$ and~$b_q\neq 0$. If $g\in \SO_A(1)$, then
  obviously $f\circ_1 g\ne 0$. Let us assume that $g\in {\SO_A(m)}$ with $m\ge 2$.
  Since~$A$ is prime and graded, there exists a homogeneous element~$c\in A$ such that~$a_pcb_q\neq 0$.
  It follows that
  $$(f\circ_p(c,1))\circ_p g=\sum_{1\leq j\leq m}(a_pcb_j,p+j-1)\neq 0.$$
  Therefore, for all nonzero ideals~$\mathcal{I}$ and~$\mathcal{J}$ of~$\SO_A$, we have~$\mathcal{I}\circ \mathcal{J}\neq 0$, namely, $\SO_A$ is prime.

  Assume that $\SO_A$ is prime. Let $a,b\in A$ be two nonzero homogeneous elements. If $a\in A_{0}$ or $b\in A_{0}$, then obviously $ab\ne 0$. Let us assume that $a,b\in \oplus_{i\geq 1} A_i$. By  Lemma~\ref{p-c},
  for nonzero elements  $(a,1)$ and $(b,1)$ there exists a homogeneous element
  $h=\sum_{1\leq j\leq m}(c_j,j)$ such that
Lemma~\ref{p-c}(i) or Lemma~\ref{p-c}(ii) holds. Since for $a,b\in \fm$, $(h \circ_j (a,1)) \circ_i (b,1)=(c_ja, j) \circ_i (b,1)=0$ for $i \neq j$,
 Lemma~\ref{p-c}(ii) cannot occur here, while in  Lemma~\ref{p-c}(i), $(a,1)\circ_{i}(h\circ_j (b,1))\neq 0$
  forces $i=1$. Hence
  $0\neq (a,1)\circ_1(h\circ_j(b,1))=(a,1)\circ_1(c_jb,j)=(ac_jb,j)$, and thus
  $ac_jb\neq 0$, namely, $A$ is prime.
  \end{proof}

The following lemma relates the just-infiniteness of the graded algebra
$A$ to that of its associated symmetric operad $\SO_A$.
\begin{lemma}\label{l3-2}
In Construction \ref{xxcon3.2}, $A$ is just-infinite if and only if $\SO_A$ is just-infinite; moreover, if
$A$ is just-infinite, then $\SO_A$ is prime.
\end{lemma}
\begin{proof}
Assume that $A$ is just-infinite. To prove $\SO_A$ is just-infinite, it suffices to show that for every nonzero element $f_m\in \SO_A(m)$  there exists an integer $i_{f_m}$ such that
$\{{\SO_A(n)}\}_{n\ge i_{f_m}}\subset \mathcal{I}(f_m)$, where $\mathcal{I}(f_m)$ denotes the ideal of $\SO_A$ generated by
$f_m$. Without loss of generality, we may assume that $f_m=\sum_{i=1}^m (a^{(i)}_{m-1}, i)$ with $a^{(i)}_{m-1}\in A_{m-1}$ and $a^{(1)}_{m-1}\neq 0$.
Since
$A$ is just-infinite, it follows that~$A$ is prime, and thus
there exists an element $b\in A$ such that $a^{(1)}_{m-1}ba^{(1)}_{m-1}\ne 0$. Set $c:=a^{(1)}_{m-1}ba^{(1)}_{m-1}$.
Then $f_m\circ_1 (ba^{(1)}_{m-1},1)=(c,1)\in \mathcal{I}(f_m)$.
As $A$ is just-infinite, we have $\dim (A/I(c))<\infty$, where $I(c)$ is the ideal of $A$ generated by
$c$.
Hence there exists an integer $j$ such that $\oplus_{k\geq j} A_k\subset I(c)$. Thus each nonzero element $g$ of $A_k$, $k\geq j$ admits a presentation
$$
g=\sum_lu_lcv_l,
$$
where $u_l,v_l$ are homogeneous elements of $A$.
Consequently
$$
\sum_l(u_l,1)\circ_1((c,1)\circ_1 (v_l,1))=(\sum_lu_lcv_l,1)=(g,1)\in \mathcal{I}(f_m).
$$
By the $\SG$-action,
$(g,i)\in \mathcal{I}(f_m)$ for all possible $i$ and therefore ${\SO_A(k+1)}\subset \mathcal{I}(f_m)$.
Let $i_{f_m}=j+1$. Then we have ${\SO_A(n)}\subset \mathcal{I}(f_m)$ for all $n\ge i_{f_m}$. Hence $\SO_A$ is just-infinite. Finally, since $A$ is just-infinite, it follows that $A$ is prime; by Lemma \ref{l3-4}, $\SO_A$ is prime.

 Conversely, assume that $\SO_A$ is just-infinite. To prove $A$ is just-infinite, it suffices to show that for each nonzero homogeneous element $g_n\in A_n$ there exists an integer $i_{g_n}$ such
that $\oplus_{j\geq i_{g_n}} A_j\subset I(g_n)$. Let $f=(g_n,1)\in \SO_A(n+1)$. Since $\SO_A$ is just-infinite, there exists an integer
$k$ such that $\{{\SO_A(m)}\}_{m\ge k}\subset \mathcal{I}(f)$. Thus, for each homogeneous element
$s\in A_{j\ge k-1}$, we have $(s,1)\in \mathcal{I}(f)$.
Hence, there exist homogeneous elements $u^1_l, v^1_l$ of $A$ such that   $$(s,1)=\sum_l(u^1_l,1)\circ_1((g_n,1)\circ_1 (v^1_l,1))
=(\sum_l u^1_lg_nv^1_l,1),$$  and consequently $s=\sum_l u^1_lg_nv^1_l\in I(g_n)$.
Setting $i_{g_n}=k-1$, we obtain $\oplus_{j\geq i_{g_n}} A_j\subset I(g_n)$. Therefore, $A$ is just-infinite, and the assertion follows.
\end{proof}

We are now ready to prove Theorem \ref{xxthm0.4}.
\subsection{Proof of Theorem \ref{xxthm0.4}}
\begin{proof}
\label{xxsec3.5}
Let $\Com$ be the operad that encodes nonunital commutative
algebras over $\FF$. It is clear that $\Com$ is a just-infinite
prime finitely generated symmetric operad with GK-dimension $1$.
The operad $\Com$ gives $r=1$; for every real number $r\in \{2\}\cup[3,\infty)$ let us take $A$ as in Remark \ref{r1.2} with
$\GK(A)=r-1\in \{1\}\cup[2,\infty)$; then $\GK(\SO_A)=r$, and $\SO_A$ is just-infinite and prime by Lemma \ref{l3-2}.
\end{proof}

\section{Shuffle operads}
\label{xxsec4}
In this section, we first recall the definition of shuffle operads, mainly following \cite[Chapter 5]{BD16},
then we construct just-infinite shuffle operads from $\NN$-graded algebras. Building on these foundations, we prove Theorem \ref{xxthm0.6}.
We also explicitly construct a two-generated shuffle operad with
GK-dimension $r$  for any real number $r>1$.

\subsection{Definition}
\label{xxsec4.1}
For an arbitrary nonempty subset~$I$ of $\NN$, we denote by $\min(I)$  the smallest element of~$I$.
\begin{definition}\label{lifting-map}
(i) Suppose that $S=\{a_1,a_2,\dots,a_n\}\subseteq\NN^*$ and $a_1<\cdots < a_n$.  We define the retraction map~$R_S$ of~$S$ and define the lifting $L_S$ of~$\{1,2,\dots,n\}$ to~$S$ as follows:
$$R_S:  S\to \{1,2,\dots,n\},  R_S(a_i)=i$$
and
$$L_S:  \{1,2,\dots,n\}\to S,  L_S(i)=a_i$$
for each $i=1,2,\dots,n$.

(ii) We call $\pi=(I_{1},\dots, I_{r})$ an \emph{ordered partition} of $\{1,2,\ldots,n\}$ if   $\{1,2,\ldots,n\}$ is the disjoint union $\bigsqcup_{j=1}^r I_{j}$ of the nonempty sets $I_{1},\dots, I_{r}$; if, in addition, $\min(I_1)<\min (I_2)<\cdots<\min (I_r)$,
then $\pi=(I_{1},\dots, I_{r})$ is called a \emph{shuffle partition} of $\{1,2,\ldots,n\}$.

Let $S=\{a_1,a_2,\dots,a_n\}=\bigsqcup_{j=1}^r I_j\subseteq\NN^*$ with $a_1<\cdots < a_n$. Then $\pi=(I_{1},\dots, I_{r})$ is called a \emph{shuffle partition} of $S$ if $R_S(\pi):=(R_S(I_{1}),\dots, R_S(I_{r}))$ is a shuffle partition of $\{1,2,\dots,n\}$; in this case, we call $R_S(\pi)$ the \emph{retraction} of  $\pi$. On the other hand, for an arbitrary shuffle partition~$\pi_1$ of $\{1,2,\ldots,n\}$, we call  $L_{S}(\pi_1):=(L_S(I_{1}),\dots, L_S(I_{r}))$ the \emph{lifted partition} of~$\pi_1$ with respect to~$S$.
\end{definition}

\begin{example}
	Let $\pi_1=(\{1,3\},\{2,4\})$ and $\pi_2=(\{2,3\},\{1,4\})$. Then  $\pi_1$ is a shuffle partition of $\{1,2,3,4\}$ while $\pi_2$  is not. Suppose~$S=\{2,5,7,9\}$. Then we have $L_{S}(\pi_1)=(\{2,7\}, \{5,9\})$.
\end{example}

\begin{definition}\cite{BD16}
	\label{def_sh-operad}
	A \emph{shuffle operad} consists of the following:
	\begin{enumerate}[(i)]
		\item
		a \emph{reduced} nonsymmetric  collection, i.e.,
		a collection $\{\PP(n)\}_{n\geq 0}$ of $\FF$-spaces  with $\PP(0)=0$;
		\item
        the {\it arity} of an element $\nu\in \PP(n)$ is defined to be $\Ar(\nu)=n$,
		\item
        an \emph{identity} element $\id\in \PP(1)$;
		\item for each shuffle partition $\pi=(I_{1},\dots, I_{r})$ of $\{1,2,\dots,n\}$ with $n_i=|I_i|$ and~$1\leq i \leq r$, a \emph{shuffle composition map}
		\[
		\gamma_{\pi}:\PP(r)\otimes\PP(n_1)\otimes\dots\otimes\PP(n_r)\to \PP(n)
		\]
	\end{enumerate}
	 satisfying the following axioms:
	\begin{enumerate}[(a)]
		
	\item (associativity axiom) for all $f\in\PP(r)$, $g_i\in\PP(q_i)$, $1\leq i\leq r$, define $t_j=\sum_{i=1}^j q_i$ for~$1\leq j\leq r$ and define $t_0=0$. Then for every set of elements $\{h_j:1\leq j\leq t_r\}\subset\PP$ such that $\sum_{j=1+t_{i-1}}^{t_i}\Ar(h_{j})=n_i$ for every~$1\leq i\leq r$,
and for all shuffle partitions $\pi_i=(J_{1+t_{i-1}},\dots, J_{t_i})$ of~$\{1, 2, \dots, n_i\}$ such that~$|J_{p}|=\Ar(h_{p})$ with~$1\leq p\leq t_r$ and~$1\leq i\leq r$,  we have
		\begin{align*}
         \label{E4.3.1}\tag{E4.3.1}
			&\gamma_{\pi}\big(f;\gamma_{\pi_1}(g_1;h_1,\dots,h_{t_1}),\dots,
			\gamma_{\pi_r}(g_r;h_{1+t_{r-1}},\dots,h_{t_r})\big)\\
			=&\
			\gamma_{\tilde{\pi}}\big(\gamma_{\pi'}(f;g_1,\dots,g_r);h_{j_1},\dots,h_{j_{t_r}}\big),
		\end{align*}
		where~$\pi'$ and~$\tilde{\pi}$ are as follows: Let~$(\mathcal{L}_{1+t_{i-1}}, \dots, \mathcal{L}_{t_i})=L_{I_i}(\pi_i)$ for~$1\leq i\leq r$, and let~$l_j=\min(\mathcal{L}_{j})$ for every~$1\leq j\leq t_r$. Then we  define~$\mathcal{R}_i=\{l_{1+t_{i-1}},\dots, l_{t_{i}}\}$ for~$1\leq i\leq r$ and define~$S=\{l_j\mid 1\leq j\leq t_r\}$. Finally, we define~$\pi'=R_S(\mathcal{R}_1,\dots, \mathcal{R}_r)$ and
$\tilde{\pi}=(\mathcal{L}_{j_1}, \dots, \mathcal{L}_{j_{t_r}})$, where~$l_{j_1}< \dots< l_{j_{t_r}}$.

\item (unit axiom) for all $a\in \PP(n)$,
		\[
		\gamma_{(\{1,\dots,n\})}(\id;a)=a,\
		\gamma_{(\{1\},\dots,\{n\})}(a;\id,\dots,\id)=a.
		\]
	\end{enumerate}
\end{definition}

\begin{example}
	 Assume that~$\mu=\mu(a_1,a_2)\in \PP(2)$ is a binary operation.
Let~$f=g_1=g_2=h_1=h_2=h_4=\mu$, $h_3=\id$.
Let~$\pi_1=(\{1,3\},\{2,4\})$, $\pi_2=(\{1\}, \{2,3\})$, and $\pi=(\{1,3,4,7\},\{2,5,6\})$.
 Then we have
	\begin{align*}
			\gamma_{\pi}\big(f;\gamma_{\pi_1}(g_1;h_1,h_{2}),
			\gamma_{\pi_2}(g_2;h_{3},h_{4})\big)
=&\gamma_{\pi}\big(\mu; \mu\big(\mu(a_1,a_3),\mu(a_2,a_4)\big),
			\mu\big(a_1,\mu(a_2,a_3)\big)\big)\\
=&\mu\big(\mu\big(\mu(a_1,a_4),\mu(a_3,a_7)\big),
			\mu\big(a_2,\mu(a_5,a_6)\big)\big).
	\end{align*}

With the notations in Definition~\ref{def_sh-operad}, we have~$I_1=\{1,3,4,7\}, I_2=\{2,5,6\}$,
$(\mathcal{L}_1,\mathcal{L}_2)=L_{I_1}(\pi_1)=(\{1, 4\} ,\{3,7\})$. Similarly, $(\mathcal{L}_3,\mathcal{L}_4)=L_{I_2}(\pi_2)=(\{2\} ,\{5,6\})$. In particular, we have $(l_1,l_2,l_3,l_4)=(1,3,2,5)$ and thus~$S=\{1,3,2,5\}$, $\mathcal{R}_1=\{1,3\}$, $\mathcal{R}_2=\{2,5\}$. Finally,
$$
\pi'=R_S(\mathcal{R}_1,\mathcal{R}_2)=(\{1,3\}, \{2,4\}),\
\tilde{\pi}=(\{1, 4\} ,\{2\} ,\{3,7\},\{5,6\}).
$$
Therefore, we have
\begin{align*}
&\gamma_{\tilde{\pi}}\big(\gamma_{\pi'}(f;g_1,g_2);h_1,h_3,h_2,h_{4}\big)\\
=&\gamma_{(\{1,4\},\{2\}, \{3,7\}, \{5,6\})}(\mu(\mu(a_1,a_3),\mu(a_2,a_4));\mu,\id,\mu,\mu) &\\
=&\mu\big(\mu\big(\mu(a_1,a_4),\mu(a_3,a_7)\big),\mu\big(a_2,\mu(a_5,a_6)\big)\big). &
\end{align*}
\end{example}

 An \emph{ideal} $\II$ of a shuffle operad $\PP$ is a
subcollection of $\PP$ such that  every shuffle composition  $\gamma_{\pi}(f;g_1,\dots,g_r)$
 lies in~$\II$ whenever at least one of $f,g_1,\dots,g_r$ lies in $\II$.    Let $\II$ and $\JJ$ be two subcollections of a shuffle operad $\PP$.
Then $\II\circ \JJ$ is defined to be the subcollection of~$\PP$ generated by all the elements of the form
$$
\gamma_{\pi}(a; b_1,\dots, b_n),
$$
where $a\in \mathcal{I}$, $b_1,\dots, b_{i-1},b_{i+1},\dots, b_n\in \PP$, $b_i\in \mathcal{J}$, $1\le i\le n$,  and $\pi$ is a shuffle partition.

\subsection{A construction of a shuffle operad from an $\NN$-graded algebra}

\begin{construction}
	\label{xxcon4.1}
Let $A:=\oplus_{i\geq0} A_i$ be a connected $\NN$-graded algebra with unit
$1_A$, and set $\fm:=\oplus_{i\geq1} A_i$.
Let $\QQ_A(0)=0$ and $\QQ_A(n)=A_{n-1}$ for all
	$n\geq1$. We say a partition $\pi$ is trivial if it is of
	the form
	$(\{1,\dots, m\}, \{m+1\}, \cdots, \{m+n-1\})$ for
	some $n,m$.  The composition of $\QQ_A$ is determined as follows, for all
	$a\in \QQ_A(n)=A_{n-1}$, $b_i\in \QQ_A(m_i)=A_{m_i-1}$ and $k, k_i\in \FF$,
	$$\gamma_{(\{1,\dots,n\})}(k1_A; a)=ka, \quad
	\gamma_{(\{1\},\dots,\{n\})}(a; k_11_A,\dots,k_n1_A)=k_1\dots k_na;$$
  when $(b_1,\dots, b_n)\neq (k_11_A,\dots,k_n1_A)$ for any $k_1,\dots, k_n\in \FF$, for every shuffle partition $\pi$ of $\{1,2,\dots, \sum_{i=1}^n{m_i}\}$,
    $$
	\gamma_{\pi}(a; b_1,\dots, b_n)
	=\begin{cases}
		a b_1\dots b_n& {\text{ $\pi$ is trivial}},\\
		0& {\text{ $\pi$ is not trivial}}.
	\end{cases}
$$

  Note that in the expression~$\gamma_{\pi}(a; b_1,\dots, b_n)$,  if $(b_1,\dots, b_n)\neq (k_11_A,\dots,k_n1_A)$ for any $k_1,\dots, k_n\in \FF$ and $\pi$ is trivial, then $ b_1\in \fm$  and $b_i\in \FF 1_A$ for every $i\geq 2$; Moreover, if $b_i\in \FF 1_A$ for every $i\geq 1$, then $\pi$ is trivial because $\pi$ is a shuffle partition. Therefore, if~$\pi$ is not trivial, then $\gamma_{\pi}(a; b_1,\dots, b_n)=0$; while if~$\pi$ is   trivial, then $\gamma_{\pi}(a; b_1,\dots, b_n)=a b_1\dots b_n$.

We claim that $\QQ_A$ is a shuffle operad with $\id=1_A$. We give a sketch proof below.
\end{construction}
\begin{proof}
 Let $f\in\QQ_A(r)$, $g_i\in\QQ_A(q_i)$, $1\leq i\leq r$.
Let $t_0=0$, $t_j=\sum_{i=1}^j q_i$,~$1\leq j\leq r$,
 and $\{h_j:1\leq j\leq t_r\}\subset\QQ_A$.
For $1\leq i\leq r$, let $\pi_i$ be a shuffle partition of $\{1,\dots,n_i\}$,  where $\sum_{j=1+t_{i-1}}^{t_i}\Ar(h_{j})=n_i$. Let $\pi$ be a shuffle partition of $\{1,\dots, \sum_{i=1}^r n_i\}$. Now, we verify \eqref{E4.3.1}. For convenience, let
us denote the formula
$\gamma_{\pi}\big(f;\gamma_{\pi_1}(g_1;h_1,\dots,h_{t_1}),\dots,
\gamma_{\pi_r}(g_r;h_{1+t_{r-1}},\dots,h_{t_r})\big)$
by LHS and denote the formula
$\gamma_{\tilde{\pi}}\big(\gamma_{\pi'}(f;g_1,\dots,g_r);h_{j_1},\dots,h_{j_{t_r}}\big)$
by RHS.

 If  $ \mbox{LHS}\neq 0$, then~$\pi$ and~$\pi_1$ are trivial. It follows that $g_i,h_j\in \FF 1_{A}$ for all~$2\leq i\leq r$ and $2\leq j\leq t_r$. Moreover, by the definition of $\pi'$ and $\tilde{\pi}$, we deduce that $\pi'$ and $\tilde{\pi}$ are both trivial. In this case, by a straightforward calculation, we have
$$\mbox{RHS}= fg_1\dots g_rh_1\dots h_{t_r}=\mbox{LHS} \neq 0.$$

If $ \mbox{RHS}\neq0$, then $\pi'$ and $\tilde{\pi}$ are both trivial, it follows that   $g_i,h_j\in \FF 1_{A}$ for all~$2\leq i\leq r$ and $2\leq j\leq t_r$.
Moreover, $\pi$ and~$\pi_1$ are trivial. It follows that
$$\mbox{LHS} =fg_1\dots g_rh_1\dots h_{t_r}=\mbox{RHS}\neq 0.$$

This proves \eqref{E4.3.1}.

The unit axiom follows from the definition of the composition of $\QQ_A$ directly. Therefore $\QQ_A$ is a shuffle operad with $\id=1_A$.
\end{proof}

Note that $A$ is finitely
generated as an algebra if and only if $\QQ_A$ is finitely
generated as a shuffle operad, and $\GK(\QQ_A)=\GK(A)$ if $A$ is finitely generated.

The following is a shuffle version of Lemma \ref{l2-1}.
Its proof is similar to that of Lemma \ref{l2-1}, and is
therefore omitted.
\begin{lemma}\label{l4-2}
  In Construction~\ref{xxcon4.1},
  \begin{enumerate}[(i)]
  \item
  $A$ is prime if and only if~$\QQ_A$ is prime;
  \item
  $A$ is just-infinite if and only if the shuffle operad $\QQ_A$ is just-infinite.
  \end{enumerate}
\end{lemma}

We are now ready to prove Theorem \ref{xxthm0.6}.
\subsection{Proof of Theorem \ref{xxthm0.6}}
\begin{proof}
By Remark \ref{r1.2}, Construction \ref{xxcon4.1} and Lemma \ref{l4-2}, the result follows.
\end{proof}

\subsection{Free shuffle operads}
\label{xxsec4.4}
To introduce free shuffle operads, we first recall the definition of  shuffle tree monomials.
\begin{definition}
	 Let $\XX=\{\XX(n)\}_{n\geq 1}$ be an operation alphabet.
	A \emph{shuffle tree monomial} (STM for short) in $\XX$ is a triple $T=(\tau,\x,\n)$, where
	\begin{enumerate}[(i)]
		\item
		$\tau$ is a PRT;
		\item
		the mapping $\x:\Int(\tau)\to \XX, v\mapsto \x(v)  $ is called a \emph{labelling} and~$|\Int(\tau)|$ is called the {\it weight} of~$T$;
		$\Ar(v)=\Ar(\x(v))$  for every~$v\in \Int(\tau)$;
		\item
		the bijection $\n:\Leaves(\tau)\to \{1,2,\dots,\Ar(\tau)\}$ is called a \emph{numbering} on leaves of $\tau$,  and it induces a numbering $\n_*$ of all vertices of $\tau$: $\n_*(v)=\n(v)$ for $v\in\Leaves(\tau)$; and
		$\n_*(v):=\min\{\n(u):u\in\Child^{\infty}(v)\cap \Leaves(\tau)\}$
		for every $v\in\Vert(\tau)\setminus\Leaves(\tau)$.  Moreover, the numbering $\n_*$ satisfies the \emph{local increasing condition}:   for each $u\in \Int(\tau)$, the ordering of the set $\Child(u)$ according to $\n_*$ is precisely the ordering given by the planar structure of $\tau$.
	\end{enumerate}
	Denote the set of all STMs in $\XX$ of arity $n$ by $\STM(n)$ and
	$\STM:=\{\STM(n)\}_{n\geq1}$.
\end{definition}

Now we recall an explicit construction of the free shuffle operad with a given set of generators.  The following definition is taken from \cite[Definition 5.3.1.5]{BD16}.
\begin{definition}\cite{BD16}
	Suppose $T_0=(\tau_0,\x_0,\n_0)\in \STM(r)$,
	$T_i=(\tau_i,\x_i,\n_i)\in \STM(n_i)$, $1\leq i\leq r$.
	For an arbitrary shuffle partition $\pi=(I_1,\dots, I_r)$ of $\{1,2,\dots,n_1+\dots+n_r\}$ with $|I_j|=n_j$,
	we define the \emph{shuffle composition}  $$
	\gamma_{\pi}(T_0;T_1,\dots,T_r):=(\tau,\x,\n),
	$$
	where
	\begin{enumerate}[(i)]
		\item
		$\tau$ is a PRT obtained by ``grafting each $T_j$ to $T_0$ at the leaf $\n_{0}^{-1}(j)$'', i.e.,
 $\tau$ is a PRT obtained by ``grafting each $T_j$ to $T_0$ by gluing the root of $T_j$  to the leaf of  $T_0$  that is numbered by $j$''. In particular, we have
		\begin{align*}
			\Root(\tau)=\Root(\tau_0),\
			\Int(\tau)=\bigsqcup_{i=0}^r\Int(\tau_i),\
			\Leaves(\tau)=\bigsqcup_{i=1}^r\Leaves(\tau_i).
		\end{align*}
		The parent function and the planar structure of $\tau$ are induced by the respective parent functions and planar structures of $\tau_j$, $0\leq j\leq r$, with the following exceptions:   Let $\Upsilon_j$ denote the root of~$\tau_j$. For each $j=1,2,\dots,r$, for the only vertex  $c_j$ in $\Child_{\tau_j}(\Upsilon_j)$, we define
		\[
		\Parent_{\tau}(c_j):=\Parent_{\tau_0}(u_j),
		\]
		where $u_j=\n_0^{-1}(j)$ is the leaf of $\tau_0$ numbered by $j$.
		\item   $\x:=\sqcup_{j=0}^r \x_j$.
		\item
		$\n(u):=L_{I_j}(\n_j(u))$, $ u\in\Leaves(\tau_j)$, $1\leq j\leq r$,
		where $L_{I_j}$ is the lifting of $\{1,2,\dots,n_j\}$  to $I_j$ in Definition~\ref{lifting-map}.
	\end{enumerate}
\end{definition}

Let $\TXsh(n)$ be the vector space with linear basis $\STM(n)$
for every $n\geq 1$, and $\TXsh(0):=\{0\}$.
Let $\TXsh:=\{\TXsh(n)\}_{n\geq0}$.

\begin{lemma}\cite{BD16}
 Extend the shuffle compositions of STMs by multilinearity to $\TXsh$. Then  $\TXsh$ becomes the free shuffle operad generated by $\XX$.
\end{lemma}

Recall that an STM $T_1=(\tau_1,\x_1,\n_1)$ is called \emph{divisible} by a (nontrivial) STM $T_2=(\tau_2,\x_2,\n_2)$, or equivalently,  $T_1$ is called a \emph{multiple} of $T_2$,  if
\begin{enumerate}[(i)]
	\item $\tau_2\simeq \tau_1' \subseteq \tau_1$;
	\item the labels of $\Int(\tau_2)$ match the labels of $\Int(\tau_1')$;
	\item
	the numbering $(\n_1)_*$ of $\Leaves(\tau_1')$ is order-isomorphic to the numbering $\n_2$.
\end{enumerate}
Roughly speaking,  $T_1$ is  \emph{divisible} by  $T_2$ if we can obtain $T_1$ by finitely many steps of shuffle compositions involving $T_2$, that is, $T_1$ lies in the ideal of $\TXsh$ generated by~$T_2$.

\subsection{Shuffle operads of GK-dimension greater than one}
\label{xxsec4.5}
In this subsection, we construct a two-generated shuffle operad of GK-dimension $\beta$, for an arbitrary real number $\beta> 1$. To simplify the computations involved, we recall the notion of the growth of a function.

Let~$\Phi$ be the set of all functions~$f: \mathbb{N} \rightarrow \mathbb{R}$  which are eventually monotone increasing and positive valued, that is,  there exists a positive integer~$n_f$ such that
$$f(n)\in \mathbb{R}^+ \mbox{ and } f(n+1)\geq f(n) \mbox{~for all~} n\geq n_f.$$
For all~$f,g\in \Phi$,  we denote~$f\leq^* g$ if there exist $c,m\in \mathbb{N}$ such that
$$f(n)\leq cg(mn)  \mbox{~for almost all~} n\in \mathbb{N}.$$
Denote~$f\sim g$ if~$f\leq^* g$ and~$g\leq^*f$. Clearly,  $\sim$ is an equivalence relation on $\Phi$.  Moreover, if $f_1\sim f_2$ and $g_1\sim g_2$, then we have~$f_1+g_1\sim f_2+g_2$.   For~$f\in \Phi$ the equivalence class~$\mathcal{G}(f)$ is called the~\emph{growth} of~$f$.  For all positive real numbers~$\alpha,\beta$, set~$f_{\alpha}(n)=n^{\alpha}$ and~$f_{\beta}(n)=n^{\beta}$. Then it is clear that~$f_{\alpha}\leq^* f_{\beta}$ if and only if we have~$\alpha \leq \beta$.

Now we recall some more basic facts on the growth of certain functions.
\begin{lemma}\label{equiv-func}
	For every positive real number~$\alpha$,  we have
	$$(\alpha+1)n^{\alpha}<(n+1)^{\alpha+1}-n^{\alpha+1} <(\alpha+1)(n+1)^\alpha.$$
	In particular, let~$f(n)=n^{\alpha}$ and let~$g(n)=(n+1)^{\alpha+1}-n^{\alpha+1}$. Then we have~$f\sim g$.
\end{lemma}
\begin{proof}
	Let~$F(x)=x^{\alpha+1}, x\in \mathbb{R}^+$. Then by Lagrange's  Mean Value Theorem,  for every~$n\in \mathbb{N}$, there exists~$\xi\in (n, n+1)$ such that
	$$F(n+1)-F(n)=F'(\xi)(n+1-n)=(\alpha+1)\xi^{\alpha}.$$
	The result follows immediately.
\end{proof}

\begin{corollary}\label{plus-one}
	For every positive real number~$\alpha$, we have $\sum_{1\leq i\leq n }i^\alpha\sim n^{\alpha+1}$.
\end{corollary}
\begin{proof}
  By Lemma~\ref{equiv-func}, we have
  $$\sum_{1\leq i\leq n }i^\alpha\sim  \sum_{1\leq i\leq n }((i+1)^{\alpha+1}-i^{\alpha+1}) \sim (n+1)^{\alpha+1}\sim n^{\alpha+1}.$$
  The proof is completed.
\end{proof}

\begin{corollary}\label{integer}
	For every positive real number~$\alpha$ and every positive integer~$m$, we have $\lfloor m^{\alpha+1}\rfloor +\lfloor m^{\alpha}\rfloor\leq  \lfloor (m+1)^{\alpha+1}\rfloor$.
\end{corollary}
\begin{proof}
By Lemma~\ref{equiv-func}, we have $\lfloor m^{\alpha+1}\rfloor +\lfloor m^{\alpha}\rfloor
\leq      \lfloor m^{\alpha+1}+m^{\alpha}\rfloor
\leq \lfloor (m+1)^{\alpha+1}\rfloor$.
\end{proof}

For a given positive integer $d \geq 2$ and a given positive real number~$\alpha$,
we shall construct a two-generated shuffle operad~$\mathcal{P}_{d, \alpha}$ of GK-dimension~$ (d \alpha+1)/(\alpha+1)$. In particular,
for $\beta \in (1,d)$,  if we choose $\alpha = \frac{\beta - 1}{d - \beta}>0$, then the Gelfand-Kirillov dimension of~$\mathcal{P}_{d, \alpha}$ is $\beta$.

Let~$\XX$ be the set consisting of two elements $x$ and $y$ with $\Ar(x)= 2$ and $\Ar(y)= d$ (see Figure \ref{xxfig8-xxsec5}),
\begin{figure}[h]
	\centering
	\begin{tikzpicture}[scale=0.6]
		\tikzstyle{every node}=[draw,thick,circle,fill=white,minimum size=6pt, inner sep=1pt]
		\node (r) at (0,0) [fill=black,minimum size=0pt,label=right:$\Upsilon_1$] {};
		\node (1) at (0,1.5)  {$x$};
		\node (2a) at (-1.5,3)  [fill=black,minimum size=0pt,label=above:$1$]{};
		\node (2c) at (1.5,3)  [fill=black,minimum size=0pt,label=above:$2$]{};
		\draw  (r) --(1)--(2a);
		\draw        (1)--(2c);
		\node[minimum size=0pt,inner sep=0pt,label=below:$x$] (name) at (0,-0.5){};
	\end{tikzpicture}
	\hspace{8mm}
	\begin{tikzpicture}[scale=0.6]
		\tikzstyle{every node}=[draw,thick,circle,fill=white,minimum size=6pt, inner sep=1pt]
		\node (r) at (0,0) [fill=black,minimum size=0pt,label=right:$\Upsilon_2$] {};
		\node (1) at (0,1.5)  {$y$};
		\node (2a) at (-1.5,3)  [fill=black,minimum size=0pt,label=above:$1$]{};
		\node (2b) at (0,3)  [fill=black,minimum size=0pt,label=above:$i$]{};
		\node (2c) at (1.5,3)  [fill=black,minimum size=0pt,label=above:$d$]{};
		\draw [dotted,line width=1pt] (-0.8,2.6)--(-0.4,2.6);
		\draw [dotted,line width=1pt] (0.4,2.6)--(0.8,2.6);
		\draw  (r) --(1)--(2a);
		\draw        (1)--(2b);
		\draw        (1)--(2c);
		\node[minimum size=0pt,inner sep=0pt,label=below:$y$] (name) at (0,-0.5){};
	\end{tikzpicture}
	\caption{}
	\label{xxfig8-xxsec5}
\end{figure}
and let~$\TXsh$ be the free shuffle operad generated by~$\XX$.  Then~$\mathsf{STM}(\XX)$ forms a linear basis for~$\TXsh$.   We will define a set~$S\subset \mathsf{STM}(\XX)$ of shuffle tree monomials such that~$\TXsh/\Id(S)$ is the desired shuffle operad~$\mathcal{P}_{d,\alpha}$, where~$\Id(S)$ is the ideal of~$\TXsh$ generated by~$S$.

In order to simplify the formulas, we define
$$x^{1}=x, \ x^{t}=\gamma_{\pi_t}(x^{t-1};x, \id,\dots,\id) $$ for every integer~$t\geq 2$,  where~$\pi_t=(\{1,2\},\{3\},\dots,\{t+1\})$   is a shuffle partition.
Let $t\geq 2$ be a positive integer and $
P_{d,t} = (p_1,\dots,p_{d})$ a $d$-tuple of integers with
$$
1=p_1< p_2 < \cdots < p_{d}\leq t + d - 1.
$$
Then we define
\[(x^{t-1}y)_{P_{d,t} }=\gamma_{\pi_t'} ( x^{t-1}; y, \id, ...,\id),\]
where~$\pi_t'=(\{p_1,\dots,p_{d}\},\{q_1\}, \dots,\{q_{t-1}\})$
is a shuffle partition  of~$\{1, \dots, t+d-1\}$. It follows that~$2\leq p_2\leq t+1$.  Moreover, for~$z\in \{x,y\}$, we define
$$y\circ_{i, \pi}z=\gamma_{\pi}(y; \id, \dots, \id, z, \id,\dots,\id),$$
where~$1\leq i\leq d$ and~$\pi$ is a shuffle partition of~$\{1, \dots, d+\Ar(z)-1\}$ of the form~$(\{1\},\dots,\{i-1\}, \{i, t_2,\dots, t_{\Ar(z)}\}, \{r_{i+1}\}, \dots, \{r_{d}\})$.
In the sequel, the notation $y\circ_{i, \pi}z$
will be used only when it makes sense.

Now we shall define~$S$ inductively on the weight $t$ of elements in~$S$.
For $t = 2$, we define
\begin{align*}
	S_2 &=\{   \gamma_{(\{1,3\},\{2\})}(x;x,\id),\
	\gamma_{(\{1,2,\dots,d\},\{d+1\})} (x;y,\id)\}\\
	&\cup \{  \gamma_{(\{1\},\{2,3\})}(x;\id,x),\
	\gamma_{(\{1\},\{2,3,\dots,d+1\})} (x;\id,y) \}\\
	&\cup  \{ y\circ_{i, \pi}z \mid  i \in \{1,2,\dots,d\}, z \in\{ x,y\}, \pi~\mbox{is~a~shuffle~partition}\}.
\end{align*}
For $t \geq 3$, if~$t \leq \lfloor 4^{\alpha + 1} \rfloor$ or
 $\lfloor m^{\alpha+1}\rfloor +\lfloor m^{\alpha}\rfloor \leq t\leq  \lfloor (m+1)^{\alpha+1}\rfloor$   for some integer~$m\geq 4$,  then  we define
$$S_t=\{(x^{t-1}y)_{P_{d,t} } \mid P_{d,t} = (p_1,\dots,p_{d}), 1=p_1< \cdots < p_{d}\leq t + d - 1, p_2\leq t-1 \}.$$
For $t \geq 3$,  if~$\lfloor m^{\alpha+1}\rfloor  <t<\lfloor m^{\alpha+1}\rfloor +\lfloor m^{\alpha}\rfloor$   for some integer $m\geq 4$, then  we define
$$S_t=\{(x^{t-1}y)_{P_{d,t} } \mid  P_{d,t} = (p_1,\dots,p_{d}), 1=p_1< \cdots < p_{d}\leq t + d - 1, p_2\leq \lfloor m^{\alpha+1}\rfloor -1\}.$$
Note that if~$\lfloor m^{\alpha+1}\rfloor  <t$, then~$\lfloor m^{\alpha+1}\rfloor -1\leq t-2$.
Finally, we define
\begin{align*}\label{pa}\tag{ZC1}
S=\cup_{t\geq 2}S_t,   \mbox{ and }
 \mathcal{P}_{d,\alpha}(\XX)=\TXsh/ \Id(S),
\end{align*}
where~$\Id(S)$ is the ideal of~$\TXsh$ generated by~$S$.
Since~$S\subseteq \mathsf{STM}(\XX)$ contains only monomials, by the Gr\"obner basis theory for shuffle operads ~\cite{DK10}, the set
$$\Irr(S)= \mathsf{STM}(\XX)\setminus\{u\in \mathsf{STM}(\XX)\mid u \mbox{ is a multiple of } s \mbox{ for some } s\in S \}$$
forms a linear basis of~$\mathcal{P}_{d,\alpha}(\XX)$.
Let~$\Irr(S)_{t}$ be the set of all elements of weight~$t$ in~$\Irr(S)$.
The following proposition explicitly characterizes $\Irr(S)_{t}$ for every $t\geq 1$.
\begin{proposition}\label{characterization-of-irr-sets}
	For every $t\geq 1$, the set $\Irr(S)_{t}$ is as follows:
	\begin{enumerate}[(i)]
		\item $\Irr(S)_{t}=\{x,y\}$  if  $t = 1$;
   \item   $\Irr(S)_{t}=\{x^2,  (xy)_{(1,\dots, i-1, i+1, \dots, d+1)} \mid 2\leq i\leq d  \} $  if  $t = 2$;
 \item   $\Irr(S)_{t}=	\{x^t, (x^{t-1}y)_{(p_1,\dots, p_d)}
			\mid   t\leq p_2\leq t+1,   1=p_1< \cdots < p_{d}\leq t + d - 1\} $  if  $3 \leq t \leq \lfloor 4^{\alpha + 1} \rfloor$ or $\lfloor m^{\alpha+1}\rfloor +\lfloor m^{\alpha}\rfloor\leq t\leq \lfloor (m+1)^{\alpha+1}\rfloor$ for~some~integer~$m\geq 4$;
 \item   $\Irr(S)_{t}=\{x^t, (x^{t-1}y)_{(p_1,\dots, p_d)}\mid \lfloor m^{\alpha+1} \rfloor \leq p_2 \leq t+1,    1=p_1< \cdots < p_{d}\leq t + d - 1 \}$  if   $\lfloor m^{\alpha+1}\rfloor  <t< \lfloor m^{\alpha+1}\rfloor +\lfloor m^{\alpha}\rfloor $
			  for~some~integer~$m\geq 4$.
	\end{enumerate}
\end{proposition}
\begin{proof}
	
	Obviously, we have $\Irr(S)_{1} = \{x,y\}$.
	Since every element in~$\Irr(S)_2$ cannot have a submonomial in~$S_t$ $(t\geq 2)$,  it follows that
	$$\Irr(S)_{2} = \{x^2,  (xy)_{(1,\dots, i-1, i+1, \dots,d+1)} \mid 2\leq i\leq d  \}.$$
	For~$t\geq 3$ and for every~$(x^{t-1}y)_{P_{d,t} }\in S_t$, we have~$p_2\leq t+1$ by the definition of~$(x^{t-1}y)_{P_{d,t}}$. And by the construction of~$S_2$, we know that each element in $\Irr(S)_t$ is of ``left comb form".
	So  we have	\begin{align*}
\Irr(S)_t&\subseteq \{x^t, (x^{t-1}y)_{(p_1,\dots,p_{d}) }\mid 3\leq p_2 \leq t+1,  1=p_1< \cdots < p_{d}\leq t + d - 1\}&\\
&=:\left\{x^t, (x^{t-1}y)_{{P_{d,t} }}
		\mid   3\leq p_2\leq t+1 \right\}.&
    \end{align*}
	Now we show that
	\begin{align*}\label{eq1-in-the-proof-of-thm-3-5}\tag{E4.13.1}
		\left\{x^t, (x^{t-1}y)_{{P_{d,t} }}
		\mid   t\leq p_2\leq t+1 \right\}\subseteq \Irr(S)_t
	\end{align*}
	for each $t\geq 3$.   For~$t\geq 3$, by the definition of $S_t$, we have
	$$\left\{x^t, (x^{t-1}y)_{P_{d,t}}
	\mid   t\leq p_2\leq t+1 \right\}\cap S_t=\emptyset.$$
Let~$u$ be a submonomial of an element in the set~$\left\{x^t, (x^{t-1}y)_{{P_{d,t} }}
	\mid   t\leq p_2\leq t+1 \right\}$ with weight~$q$ satisfying~$2\leq q\leq t-1$.  Since~$(x^{t-1}y)_{P_{d,t}}$~is a shuffle tree monomial and $t\leq p_2<\dots<p_d\leq t+d-1$, it follows that~$|\{t,\dots, t+d-1\}\setminus\{p_2,\dots,p_d\}|=1$.  Therefore,  if~$u$ is not of the form~$x^q$, then $u$ is of the form~$(x^{q-1}y)_{(1,q+1, q+2,\dots, q+d-1)}$.  Neither $x^q$ nor $(x^{q-1}y)_{(1,q+1, q+2,\dots, q+d-1)}$ lies in~$S_q$.
So we deduce that~\eqref{eq1-in-the-proof-of-thm-3-5} holds.
	
	For $3\leq t\leq \lfloor 4^{\alpha+1}\rfloor $ or    $\lfloor m^{\alpha+1} \rfloor +\lfloor m^{\alpha} \rfloor  \leq  t \leq \lfloor (m+1)^{\alpha+1} \rfloor$   with~$m\geq 4$,  the definition of $S_t$ implies that
	\begin{align*}\label{eq2-in-the-proof-of-thm-3-5}\tag{E4.13.2}
		\Irr(S)_{t}\subseteq	\left\{x^t, (x^{t-1}y)_{{P_{d,t} }}
		\mid   t\leq p_2\leq t+1 \right\}.
	\end{align*}
	By \eqref{eq1-in-the-proof-of-thm-3-5} and \eqref{eq2-in-the-proof-of-thm-3-5}, we obtain
	$$\Irr(S)_{t}=\left\{x^t, (x^{t-1}y)_{{P_{d,t} }}
	\mid   t\leq p_2\leq t+1 \right\}$$ when $3\leq t\leq \lfloor 4^{\alpha+1}\rfloor $ or   $\lfloor m^{\alpha+1} \rfloor +\lfloor m^{\alpha} \rfloor  \leq  t \leq \lfloor (m+1)^{\alpha+1} \rfloor$  with~$m\geq 4$.
	
	When  $\lfloor m^{\alpha+1} \rfloor< t <\lfloor m^{\alpha+1} \rfloor +\lfloor m^{\alpha} \rfloor$  for some integer $m\geq 4$, we claim that
	\begin{align*}\label{eq3-in-the-proof-of-thm-3-5}\tag{E4.13.3}
		\Irr(S)_{t}\supseteq \{x^t, (x^{t-1}y)_{P_{d,t} } \mid  \lfloor m^{\alpha+1} \rfloor \leq p_2 \leq t+1 \}.
	\end{align*}
	By the construction of~$S_t$, it suffices to show that each submonomial $v$ of an element in the set~$\{x^t, (x^{t-1}y)_{P_{d,t} } \mid  \lfloor m^{\alpha+1} \rfloor \leq p_2 \leq t+1 \}$ with weight~$2\leq q<t$ does not lie in~$S_q$. Without loss of generality, assume that~$v\neq x^q$. Then $(x^{t-1}y)_{P_{d,t} }$ is a multiple of~$v$.
Since~$(x^{t-1}y)_{P_{d,t} } $  is a shuffle tree monomial, and~$p_2\geq \lfloor m^{\alpha+1} \rfloor$,   it follows that  $2,\dots,\lfloor m^{\alpha+1} \rfloor-1 $ are numbering some leaves whose parents are labeled by~$x$.
Moreover,  we have~$v=(x^{q-1}y)_{R_{d,q}}$ for some $d$-tuple~$R_{d,q}=(1, p_2',\dots, p_d')$. 
	
 First, assume that~$\lfloor m^{\alpha+1} \rfloor< q<t<\lfloor m^{\alpha+1} \rfloor +\lfloor m^{\alpha} \rfloor$ for the integer~$m$. Then the leaves numbered by~$2,\dots,\lfloor m^{\alpha+1} \rfloor-1 $   still remain in~$v$, and the parent of such a leaf is labeled by~$x$.	 Therefore, we deduce that~$p_2'\geq \lfloor m^{\alpha+1} \rfloor$ and thus~$v$ does not lie in~$S_q$.

	Now we assume that~$q\leq \lfloor m^{\alpha+1} \rfloor$ for the above given integer~$m$. Then~$q-1\leq \lfloor m^{\alpha+1} \rfloor-1$. It follows that the leaves numbered by~$2,\dots,q-1  $  remain in~$v$, and the parent of such a leaf is labeled by~$x$.	Therefore, we deduce that~$v=(x^{q-1}y)_{(1, p_2',\dots, p_d')}$ with $p_2'\geq q$, which does not lie in~$S_q$. The proof for the claim~\eqref{eq3-in-the-proof-of-thm-3-5} is completed.
	
	Finally, for~$\lfloor m^{\alpha+1}\rfloor  <t<\lfloor m^{\alpha+1}\rfloor +\lfloor m^{\alpha}\rfloor$, by the definition of~$S_t$, we obtain
	$$\Irr(S)_{t}\subseteq \{x^t, (x^{t-1}y)_{P_{d,t} } \mid  \lfloor m^{\alpha+1} \rfloor \leq p_2 \leq t+1 \}.$$
	Therefore, we have
	$$\Irr(S)_{t}=\{x^t, (x^{t-1}y)_{P_{d,t} } \mid  \lfloor m^{\alpha+1} \rfloor \leq p_2 \leq t+1 \}$$
	for every integer~$t$ satisfying~$\lfloor m^{\alpha+1}\rfloor  <t<\lfloor m^{\alpha+1}\rfloor +\lfloor m^{\alpha}\rfloor$.
\end{proof}

We are now ready to prove Theorem \ref{xxthm0.5}.
\subsection{Proof of Theorem \ref{xxthm0.5}}
\begin{theorem}\label{zzthm-shu-nogap}
	For every real number~$\beta\in(1,d)$, let~$\alpha=(\beta-1)/(d-\beta)$  and let~$\mathcal{P}_{d,\alpha}(\XX)$ be as in \eqref{pa}. Then we have $\GK(\mathcal{P}_{d,\alpha}(\XX))=\beta$.
\end{theorem}

\begin{proof}
	Denote by~$f(t)$ the cardinality of the set~$\Irr(S)_{t}$.   By Proposition \ref{characterization-of-irr-sets},  for every integer~$t$ satisfying $\lfloor m^{\alpha+1} \rfloor +\lfloor m^{\alpha} \rfloor  \leq t \leq \lfloor (m+1)^{\alpha+1} \rfloor$ for some~$m\geq 4$,
	we have~$\Irr(S)_{t}=\left\{x^t, (x^{t-1}y)_{ (p_1,\dots, p_d)}
			\mid   t\leq p_2\leq t+1,  1=p_1< \cdots < p_{d}\leq t + d - 1 \right\}$.
It follows that~$f(t)=d+1$.
Similarly, for~$\lfloor m^{\alpha+1}\rfloor  <t< \lfloor m^{\alpha+1}\rfloor +\lfloor m^{\alpha}\rfloor$, it is straightforward to show that
	$$f(t)=1+\left(
	{\begin{array}{*{20}c}
			t+d- \lfloor m^{\alpha+1}\rfloor  \\
			d-1  \\
	\end{array}} \right).$$
	Therefore, for~$m\geq 4$, we have 
\begin{align*}
  &\sum_{t=\lfloor m^{\alpha+1}\rfloor+1}^{\lfloor (m+1)^{\alpha+1}\rfloor} f(t)&\\
  =&   \sum_{t=\lfloor m^{\alpha+1}\rfloor +\lfloor m^{\alpha}\rfloor}^{\lfloor (m+1)^{\alpha+1}\rfloor} (d+1)
  +\sum_{t=\lfloor m^{\alpha+1}\rfloor+1}^{\lfloor m^{\alpha+1}\rfloor +\lfloor m^{\alpha}\rfloor-1} \left(
	{\begin{array}{*{20}c}
			t+d- \lfloor m^{\alpha+1}\rfloor  \\
			d-1  \\
	\end{array}} \right)+\lfloor m^{\alpha}\rfloor-1&\\
 =&  \sum_{t=\lfloor m^{\alpha+1}\rfloor +\lfloor m^{\alpha}\rfloor}^{\lfloor (m+1)^{\alpha+1}\rfloor} (d+1)+\sum_{k=1}^{\lfloor m^{\alpha}\rfloor-1}  \left(
	{\begin{array}{*{20}c}
			d+k \\
			d-1  \\
	\end{array}} \right)+\lfloor m^{\alpha}\rfloor-1&\\
 \sim &  \sum_{t=\lfloor m^{\alpha+1}\rfloor +\lfloor m^{\alpha}\rfloor}^{\lfloor (m+1)^{\alpha+1}\rfloor} (d+1)+\sum_{k=1}^{\lfloor m^{\alpha}\rfloor-1}  k^{d-1}+\lfloor m^{\alpha}\rfloor-1&\\
 \sim &  \sum_{t=\lfloor m^{\alpha+1}\rfloor +\lfloor m^{\alpha}\rfloor}^{\lfloor (m+1)^{\alpha+1}\rfloor} (d+1)+(\lfloor m^{\alpha}\rfloor-1)^{d}  \mbox{ (by Corollary \ref{plus-one})}&\\
  \sim &  \sum_{t=\lfloor m^{\alpha+1}\rfloor +\lfloor m^{\alpha}\rfloor}^{\lfloor (m+1)^{\alpha+1}\rfloor} (d+1)+m^{d\alpha} &
\end{align*}

By Corollary~\ref{plus-one} and by the assumption that~$d>1$, it follows that 
$$ \sum_{t=\lfloor 4^{\alpha+1}\rfloor+1}^{\lfloor (m+1)^{\alpha+1}\rfloor} f(t)
		\leq^*    (d+1)  (m+1)^{\alpha+1}
		+ \sum_{l=4}^{m}l^{d\alpha}
 \sim      m^{\alpha+1}+
		m^{d\alpha+1}
		 \sim m^{d \alpha + 1}.
$$
and
$$ \sum_{t=\lfloor 4^{\alpha+1}\rfloor+1}^{\lfloor (m+1)^{\alpha+1}\rfloor} f(t)
		\geq ^*
		  \sum_{l=4}^{m}l^{d\alpha}
 \sim
		m^{d\alpha+1}.	
$$
So we obtain
$$\sum_{t=\lfloor 4^{\alpha+1}\rfloor+1}^{\lfloor (m+1)^{\alpha+1}\rfloor} f(t) \sim m^{d\alpha+1}.$$
For every positive integer~$n$, there exists an integer~$m$ such that ${\lfloor m^{\alpha+1}\rfloor} < n \leq {\lfloor (m+1)^{\alpha+1}\rfloor}$,  then we have
$m\sim n^{\frac{1}{\alpha + 1}}$ and thus
	\begin{eqnarray*}
		{\mathop\sum\limits_{t=1}^{n}} f(t)\sim \sum_{t=\lfloor 4^{\alpha+1}\rfloor+1}^{\lfloor (m+1)^{\alpha+1}\rfloor} f(t) \sim m^{d\alpha+1}
		\sim n^{\frac{d \alpha + 1}{\alpha + 1}}.
	\end{eqnarray*}
	Since~$\mathcal{P}_{d,\alpha}(\XX)$ is a finitely generated locally finite shuffle operad, by a reasoning similar to that in the proof of \cite[Lemma 4.3]{QXZZ23} (or by a straightforward calculation), we have~${\mathop\sum\limits_{t=1}^{n}} f(t) \sim {\mathop\sum\limits_{t=1}^{n}} \dim(\mathcal{P}_{d,\alpha}(\XX)(t)) $, where $\dim(\mathcal{P}_{d,\alpha}(\XX)(t)) $ is the dimension of $\mathcal{P}_{d,\alpha}(\XX)(t)$.  Therefore, we have
	$$\GK(\mathcal{P}_{d,\alpha}(\XX))={\frac{d \alpha + 1}{\alpha + 1}}=\beta.$$
	The proof is completed.
\end{proof}

It is straightforward to see that the shuffle suboperad of $\mathcal{P}_{d,\alpha}(\XX)$ generated by~$x$ has Gelfand-Kirillov dimension 1, whereas the shuffle suboperad generated by $y$ has Gelfand-Kirillov dimension 0. Combining this with Theorem~\ref{zzthm-shu-nogap} yields that for every real number~$\beta \geq 1$, there exists a finitely generated shuffle operad of Gelfand-Kirillov dimension~$\beta$.

Conversely, no finitely generated shuffle operad has Gelfand-Kirillov dimension strictly between 0 and 1. Let~$\PP$ be a shuffle operad generated by~$\{x_1,\dots, x_m\}$ with $\max\{\Ar(x_i) \mid 1\leq i\leq m\}=M$.
If there exists a positive integer~$n_0$ such that~$\sum_{n_0M <i\leq (n_0+1)M}\dim \PP(i)=0$, then $\dim \PP(i)=0$ for every~$i>(n_0+1)M$, and thus $\GK(\PP)=0$. On the other hand, if for every positive integer~$n_0$ we have~$\sum_{n_0M <i\leq (n_0+1)M}\dim \PP(i)\geq 1$, then $\sum_{1\leq i\leq nM}\dim  \PP(i)\geq n $, and thus~$\GK(\PP)\geq 1$.

\section*{Acknowledgments}
The  authors thank Yanhua Wang for her valuable suggestions. Y. Li and X.-G. Zhao would like to thank C.-H. Li and the Department of Mathematics at Southern University of Science
and Technology for their hospitality during the visit. Y. Li was
partially supported by the Special Project for Key Fields of the Education Department of Guangdong Province (No. 2026ZDZX1028).
Z.-H. Qi was partially supported by the National Natural Science
Foundation of China (No. 11771085). Y.-J. Xu was partially
supported by Shandong Provincial Natural Science Foundation (No. ZR2024MA052). J.J. Zhang was partially
supported by the US National Science Foundation (Nos. DMS-2001015 and DMS-2302087). Z.-R. Zhang was supported by the
Guangdong Basic and Applied Basic Research Foundation (No. 2024A1515013122).
X.-G. Zhao was partially supported by
the Guangdong Basic and Applied Basic Research Foundation (No. 2023A1515011690) and the Characteristic Innovation Project of Guangdong Provincial Department of Education (Nos. 2023KTSCX145, 2025KTSCX145).

\section*{Conflict of Interest}
The authors declare that they have no conflict of interest.

%%%%%%%%%%%%%%%%%%%%%%%
\bibliographystyle{amsalpha}%{amsplain}%
%\bibliography{XZ}

\end{document}